%% file: main.tex
\documentclass[11pt,a4paper]{article}
\usepackage{amsmath,amssymb,amsthm}
\usepackage{mathrsfs}
\usepackage{xcolor}
\usepackage[hidelinks]{hyperref}
\ifdefined\pdfpagewidth
  \pdfpagewidth=\paperwidth
  \pdfpageheight=\paperheight
\fi
\ifdefined
\fi

\providecommand{\pdfbookmark}[3][]{}

\newcommand{\toprule}{\noalign{\hrule height 0.8pt\relax\vskip 0.65ex}}
\newcommand{\midrule}{\noalign{\vskip 0.4ex\hrule height 0.4pt\relax\vskip 0.65ex}}
\newcommand{\bottomrule}{\noalign{\vskip 0.4ex\hrule height 0.8pt\relax}}

\numberwithin{equation}{section}
\theoremstyle{definition}
\newtheorem{theorem}{Theorem}[section]
\newtheorem{proposition}[theorem]{Proposition}
\newtheorem{lemma}[theorem]{Lemma}
\newtheorem{corollary}[theorem]{Corollary}
\newtheorem{remark}[theorem]{Remark}
\newcommand{\R}{\mathbb R}
\newcommand{\E}{\mathbb E}
\newcommand{\PP}{\mathbb P}
\newcommand{\ind}{\mathbf 1}
\newcommand{\tN}{\widetilde N}

\newcommand{\Lsub}{L_{<}}
\newcommand{\Ccrit}{C_{\mathrm{crit}}}

\newcommand{\taup}[1]{\tau^+_{#1}}
\newcommand{\taum}[1]{\tau^-_{#1}}
\newcommand{\criteriaE}{\hyperref[crit:E]{\textup{(E)}}}
\newcommand{\criteriaS}{\hyperref[crit:S]{\textup{(P)}}}
\title{Entrance and Persistence Criteria at Zero\\for Stable Jump--Diffusions}
\author{Bo-Jyun Li\textsuperscript{1}\quad Xiaowen Zhou\textsuperscript{2}\\[1ex]
\small\itshape\textsuperscript{1}Department of Mathematical Sciences, National Chengchi University, Taipei, Taiwan\\
\small\itshape\textsuperscript{2}Department of Mathematics and Statistics, Concordia University, Montreal, Canada}
\date{\today }
\begin{document}
\maketitle
\input{abstract}

\input{01-introduction}

\input{02-main-results}

\input{03-preliminary}

\input{04-proofs}

\appendix

\input{append}

\input{references}

\end{document}

%% file: abstract.tex
\begin{abstract}
For one-dimensional stable jump–diffusions with index $\alpha$ and power exponents for the drift, diffusion coefficient, and jump rate, we establish sharp criteria for entrance from zero and for persistence at zero. 
The proofs treat the cases of fully compensated stable jumps for \(1<\alpha<2\), stable jumps compensated up to size one for \(\alpha=1\), and uncompensated stable jumps for \(0<\alpha<1\) separately, 
and use stopped Foster--Lyapunov type estimates, test functions based on \(-\log x\) with a power correction, and bounded approximations of power functions. Both criteria are formulated in terms of upper-passage probabilities as the positive initial state tends to zero.
\end{abstract}

%% file: 01-introduction.tex
\section{Introduction}
Consider the stochastic differential equation
\begin{equation}\label{eq:intro-sde}
X_t=x+\int_0^t\mu X_s^{r_1}\,ds+\int_0^t\sigma X_{s-}^{r_2}\,dW_s+\int_0^t\int_0^\infty\int_0^{\gamma X_{s-}^{r_3}}z\,\widetilde N(ds,dz,du),
\end{equation}
absorbed at zero, where $W$ is a Brownian motion and $\widetilde N$ is an independent compensated Poisson random measure whose L\'evy measure is stable with index $\alpha\in(0,2)$. Equation~\eqref{eq:intro-sde} describes the case $1<\alpha<2$, in which jumps are fully compensated. When $\alpha=1$, only the jumps of size at most one are compensated, and when $0<\alpha<1$, no compensation is applied, so the jumps are driven by a stable subordinator. The three models are formulated exactly in Section~\ref{sec:models}.

In this paper, we study the upper passage of the process as the positive initial state tends to zero. Write $\tau_b^+$ for the first time the process exceeds $b$. For every $T>0$, the entrance condition~(E) requires $\liminf_{x\downarrow 0}\mathbb{P}_x(\tau_b^+\leq T)$ to tend to one as $b\downarrow 0$. The persistence condition~(P) requires the probability of crossing any fixed positive level within a fixed finite time to tend to zero as the initial state tends to zero.

Li et al.~\cite{LYZ} study extinction, explosion, and coming down from infinity for nonlinear branching equations with state-dependent drift, Gaussian variance, and jump rates. In their fully compensated equation, the coefficients specialize in this paper to $\mu x^{r_1}$, $\sigma^2x^{2r_2}$ and $\gamma x^{r_3}$; full compensation requires a finite first moment of the large jumps. Ma et al.~\cite{MYZ} treat the critical cases left open in~\cite{LYZ}, where the coefficients and powers satisfy linear relations. Using Foster--Lyapunov type techniques with logarithmic test functions, they give conditions for non-extinction, non-explosion, coming down from infinity, and staying infinite. Their formulation covers the index-one model directly and the subordinator model after the drift correction in \eqref{eq:drift-correction} of this paper.


Berestycki et al.~\cite{BDMZ} study a self-similar special case of~\eqref{eq:intro-sde}.
Suppose that $1<\alpha<2$, $\sigma=0$, $\gamma>0$, $\mu\geq 0$, $0<r_1<1$, and $r_3=r_1+\alpha-1$.
After the time change $Y_t=X_{t/\gamma}$, the process $Y$, absorbed at zero, has the same law as their absorbed solution with $\beta=r_3/\alpha$, $\eta=r_1$, and $\theta=\mu/\gamma$. By their Theorem~1.1, the process started from $x>0$ hits zero in finite time almost surely if $\mu<\gamma\Gamma(\alpha)$, and almost surely never hits zero if $\mu\geq\gamma\Gamma(\alpha)$. In this same parameter regime, our Theorem~\ref{thm:comp}  shows that the entrance
condition~(E) holds exactly when $\mu\geq\gamma\Gamma(\alpha)$.

In this case $Y$ is a positive self-similar Markov process. More generally, every model with $\alpha\ne1$ and $r_1<1$ in which all terms have the same power in the generator applied to $\log x$ is a positive self-similar Markov process, as shown in Remark~\ref{rem:homogeneous}. Bertoin and Caballero~\cite{BC02}  study
entrance from zero for increasing self-similar processes. Using Lamperti's transformation,
Caballero and Chaumont~\cite{CC06}  characterize when the laws started from $x > 0$ converge weakly as
$x  \downarrow0$ to the law of a process that leaves zero immediately. Chaumont et al.~\cite{CKPR12}  give a formula for
the entrance law when the underlying L\'evy process oscillates. Our condition (E) concerns upper
passage from small positive initial states and also applies without self-similarity.


Foucart and Rebotier~\cite{FR} study continuous-state branching processes with L\'evy--Khintchine drift-interaction. They classify boundaries and construct Fellerian extensions in that setting. 
Their generator includes the subfamily with linear jump rate described in Remark~\ref{rem:FR}.


Foucart et al.~\cite{FLZ21} study time-changed spectrally positive L\'evy processes started from infinity, that is, processes without negative jumps, and Baguley et al.~\cite{BDS} extend this to time-changed L\'evy processes with negative jumps. Both works concern entrance at infinity, whereas we study entrance at zero. At index one, Bai and Yang~\cite{BaiYang} give necessary and sufficient conditions for extinction, explosion and coming down from infinity of nonlinear Neveu branching. Our index-one model follows the L\'evy--Khintchine convention of Sato~\cite{Sato}, whose fixed truncation produces the logarithmic factor computed in Section~\ref{sec:powers}.


By Theorems~\ref{thm:comp}--\ref{thm:sub}, exactly one of \criteriaE\ and \criteriaS ~holds for each model. Theorem~\ref{thm:comp} shows that, for fully compensated stable noise with $1<\alpha<2$, entrance holds exactly when $r_1<1$, $\mu>0$, no noise term has a smaller power of $x$ than the drift in the generator applied to $\log x$, and $\mu$ is at least the sum of $\sigma^2/2$ and $\gamma\Gamma(\alpha)$ over the noise terms with the same power. Theorem~\ref{thm:endpoint} gives the same conditions at index one, except that the jump term must have a strictly larger power. Both theorems cover the critical cases of equality. Theorem~\ref{thm:sub} shows that, for uncompensated stable noise with $0<\alpha<1$, entrance holds exactly when the smallest power in the generator applied to $\log x$ is negative and the coefficients at this power have a nonnegative sum. Since the jump term contributes a positive coefficient, subordinator noise can produce entrance despite a negative drift.

The three results share a common explanation. 
We compare the powers of $x$ in the generator applied to $\log x$. At index one, the jump term carries an additional logarithmic factor, which must also be taken into account.
If several terms have the smallest power, their coefficients may cancel out, so a comparison of exponents does not settle the critical case. The compensation convention also matters. Fully compensated stable noise above index one and uncompensated stable noise below index one contribute opposite signs to the generator applied to $\log x$; fixed truncation at index one introduces a logarithmic factor.

We work directly near zero using the stopped Foster--Lyapunov method of Ma et al.~\cite{MYZ}, since the transformation $x\mapsto 1/x$ would reverse the direction of the jumps. Our persistence criterion adapts their Lemma 3.1. To remove the lower stopping level in that estimate, we use the compensation formula to show that, almost surely, no positive jump occurs from a zero left limit before absorption. 

The entrance proof uses two test functions. First, following the argument of \cite[Lemma 3.2(i)]{MYZ}, we choose a nonnegative test function that agrees with $A-\log x-x^p$ near zero. For each $0<x<b$ with $b$ sufficiently small, this shows that the probability of reaching $a$ before passing above $b$ tends to zero as $a\downarrow0$. 
The correction $-x^p$ gives a strict generator inequality even when the leading terms in the generator applied to $\log x$ cancel. We choose $p>0$ smaller than the gap between the smallest exponent and each larger exponent that occurs, so the correction dominates the remaining higher-order terms near zero. Second, we use a bounded test function that agrees with $x^p$ up to a fixed multiple of $b$. In the entrance regimes, this gives a uniform bound on the mean time to pass above $b$: at most $\widetilde{K}b^{1-r_1}$ for $1\leq\alpha<2$, and at most $\widetilde{K}b^{-d}$  for $0<\alpha<1$, where $d<0$ is the smallest exponent among the active terms in the generator applied to $\log x$. These bounds tend to zero as $b\downarrow0$, uniformly over $0<x<b$, which yields the entrance condition (E).

In the Appendix we prove Proposition~\ref{prop:PU} by adapting the localization argument of Li et al. \cite[Theorem 3.1]{LYZ} to
a fixed Brownian motion and Poisson random measure.
Related results appear in Li and Mytnik~\cite{LM}, who give Yamada--Watanabe type criteria for pathwise uniqueness and strong solutions of jump equations with nondecreasing jump coefficients, and in Fournier~\cite{Fournier} for equations driven by stable processes. 
For $0<\alpha<1$, the jump term in~\eqref{eq:sde-sub} has the same marked Poisson
form as in Fournier~\cite[Eq.~(4)]{Fournier}.
His Lemma~1 relates this formulation, in law and in the absence of a Brownian term,
to an equation driven by a stable subordinator with coefficient
$\gamma^{1/\alpha}x^{r_3/\alpha}$. Proposition~\ref{prop:PU} proves pathwise uniqueness up to absorption or
explosion for solutions started from the same $x>0$ and driven
by the same Brownian motion $W$ and Poisson random measure $N$.

Section~\ref{sec:models} defines the models and boundary criteria, Section~\ref{sec:classification} states the classifications, and Section~\ref{sec:examples} presents examples. Section~\ref{sec3} collects the generators, the stopped Lyapunov estimates and the power identities, and Section~\ref{sec:proofs} contains the proofs. The Appendix gives the drift correction and the proof of pathwise uniqueness.

%% file: 02-main-results.tex
\section{Main results}
Throughout this paper, we assume that
\begin{equation}\label{eq:coef}
r_1>0,\qquad r_2,r_3\ge0,\qquad \mu\in\R,\qquad \sigma,\gamma\ge0.
\end{equation}

\subsection{Models and passage times}\label{sec:models}


Let $W$ be a Brownian motion and $N(ds,dz,du)$ be an independent Poisson random measure with intensity $ds\,\nu_\alpha(dz)\,du$, where the measure $\nu_\alpha$ depends on the stable index $\alpha\in(0,2)$ and is specified in each of the three cases below. We use $\tN$ to denote the compensated Poisson random measure of $N$.

Adopting the convention $\inf\emptyset=\infty$, let $\zeta:=\lim\limits_{M\to\infty}\inf\{t>0:X_t\ge M\}$ be the explosion time, that is, the first time of reaching infinity, and let $\tau_0:=\inf\{0\le t<\zeta:X_t=0\}$ be the absorption time, that is, the first time of hitting zero before explosion. If there is no explosion, then $\zeta=\infty$. We consider the process only before explosion, and in each of the three cases below, zero is an absorbing state.


For $1<\alpha<2$, let
\begin{equation}\label{eq:nu-comp}
\nu_\alpha(dz):=c_\alpha z^{-1-\alpha}\,dz,\qquad c_\alpha:=\frac{\alpha(\alpha-1)}{\Gamma(2-\alpha)}>0,
\end{equation}
and consider the following SDE:

\begin{equation}\label{eq:sde-comp}
\begin{aligned}
X_t={}&x+\int_0^t\mu X_s^{r_1}\,ds+\int_0^t\sigma X_{s-}^{r_2}\,dW_s\\
&+\int_0^t\int_0^\infty\int_0^{\gamma X_{s-}^{r_3}}z\tN(ds,dz,du),\qquad t<\tau_0\wedge\zeta.
\end{aligned}
\end{equation}

For $\alpha=1$, let
\begin{equation}\label{eq:nu2-comp}
\nu_1(dz):=c_1 z^{-2}\,dz,\qquad c_1>0,
\end{equation}
and consider the following SDE:

\begin{equation}\label{eq:sde-one}
\begin{aligned}
X_t={}&x+\int_0^t\mu X_s^{r_1}\,ds+\int_0^t\sigma X_{s-}^{r_2}\,dW_s\\
&+\int_0^t\int_{(0,1]}\int_0^{\gamma X_{s-}^{r_3}}z\tN(ds,dz,du)\\
&+\int_0^t\int_{(1,\infty)}\int_0^{\gamma X_{s-}^{r_3}}zN(ds,dz,du),\qquad t<\tau_0\wedge\zeta.
\end{aligned}
\end{equation}

For $0<\alpha<1$, let
\begin{equation}\label{eq:nu-sub}
\nu_\alpha(dz):=c_\alpha z^{-1-\alpha}\,dz,\qquad c_\alpha:=\frac{\alpha}{\Gamma(1-\alpha)}>0,
\end{equation}
and consider the following SDE:

\begin{equation}\label{eq:sde-sub}
\begin{aligned}
X_t={}&x+\int_0^t\mu X_s^{r_1}\,ds+\int_0^t\sigma X_{s-}^{r_2}\,dW_s\\
&+\int_0^t\int_0^\infty\int_0^{\gamma X_{s-}^{r_3}}zN(ds,dz,du),\qquad t<\tau_0\wedge\zeta.
\end{aligned}
\end{equation}

For each of the three models, the process $(X_{t\wedge\tau_0})_{t\ge0}$ is defined on a filtered probability space $(\Omega,\mathscr{F},\mathscr{F}_t,\PP)$. We use $\PP_x$ to denote the law with a positive initial state $x$, and write $\E_x$ for its expectation. For $0<a<x<b$ write
\[
\taum a:=\inf\{0\le t<\zeta:X_t\le a\},\quad
\taup b:=\inf\{0\le t<\zeta:X_t>b\},\quad
S_{a,b,t}:=\taum a\wedge\taup b\wedge t.
\]
Since $X$ has no negative jumps, the downward passages are continuous. 
Explosion is preceded by passage through every finite upper level, so the stopped values $X_{S_{a,b,t}}$ are always finite.

We distinguish two properties of the laws started from positive states:
the condition of \emph{instantaneous entrance} from zero is
\begin{equation*}\tag{E}\label{crit:E}
\lim_{b\downarrow0}\liminf_{x\downarrow0}\PP_x(\taup b\le T)=1\qquad\text{for every }T>0.
\end{equation*}
The condition of \emph{persistence} at zero is
\begin{equation*}\tag{P}\label{crit:S}
\lim_{b\downarrow0}\liminf_{x\downarrow0}\PP_x(\taup b>T)=1\qquad\text{for every }T>0.
\end{equation*}


Here pathwise uniqueness concerns solutions with the same initial value, driven by the same Brownian motion $W$ and Poisson random measure $N$, under the absorption and explosion conventions above.
\begin{proposition}[Pathwise uniqueness]\label{prop:PU}
For each of the equations \eqref{eq:sde-comp}, \eqref{eq:sde-one}, and \eqref{eq:sde-sub}, pathwise uniqueness holds from every fixed initial state $x>0$ up to absorption or explosion. Any two solutions $X$ and $\widehat X$ with the same initial value and driving noises $W,N$ satisfy
\[
\PP_x\bigl(X_t=\widehat X_t\text{ for all }0\le t<\tau_0\wedge\zeta\bigr)=1.
\]
In particular, their absorption and explosion times agree. With both solutions absorbed at zero and sent to infinity on explosion, the completed processes are indistinguishable.
\end{proposition}
In the fully compensated case $1<\alpha<2$, the proposition follows from the localization argument of Li et al.~\cite[Theorem~3.1]{LYZ}. In the notation of~\cite{LYZ}, the coefficients of \eqref{eq:sde-comp} are
\[
\gamma_0(x)=\mu x^{r_1},\qquad 
\gamma_1(x)=\sigma^2x^{2r_2},\qquad \gamma_2(x)=\gamma x^{r_3},
\]
which are locally Lipschitz on $(0,\infty)$. The Appendix treats all three cases together.


\subsection{Main classification theorems}\label{sec:classification}
This section is devoted to the classification theorem for each of the three models of Section~\ref{sec:models}. Theorems~\ref{thm:comp}, \ref{thm:endpoint} and~\ref{thm:sub} treat SDEs~\eqref{eq:sde-comp}, \eqref{eq:sde-one} and~\eqref{eq:sde-sub}, with $1<\alpha<2$, $\alpha=1$ and $0<\alpha<1$, respectively. Each theorem gives a necessary and sufficient condition on the parameters under which the instantaneous entrance condition \criteriaE\ holds, and shows that the persistence condition \criteriaS\ holds otherwise. Whenever \criteriaE\ holds, it also gives an upper bound on $\sup_{0<x<b}\E_x\taup b$ that tends to zero as $b\downarrow0$. The conditions are obtained by comparing the powers of $x$ in the generator applied to $\log x$.


We call the Brownian term \emph{active} if $\sigma>0$ and the jump term \emph{active} if $\gamma>0$. For the active terms, we define
\[
\Delta_B:=2r_2-r_1-1,\quad
\Delta_J:=r_3-r_1-(\alpha-1),\quad
\Ccrit:=\frac{\sigma^2}{2}\ind_{\{\Delta_B=0\}}+\gamma\Gamma(\alpha)\ind_{\{\Delta_J=0\}}.
\]
If the Brownian term is inactive, we set $\Delta_B=+\infty$; if the jump term is inactive, we set $\Delta_J=+\infty$.

\begin{theorem}[Classification for $1<\alpha<2$]\label{thm:comp}
 Consider SDE \eqref{eq:sde-comp}. The condition \criteriaE\ holds exactly when
\begin{equation}\label{eq:comp-entrance}
r_1<1,\qquad \mu>0,\qquad \Delta_B,\Delta_J\ge0,\qquad \mu\ge\Ccrit.
\end{equation}
Otherwise, the persistence condition \criteriaS\ holds. If \eqref{eq:comp-entrance} holds, there are $\widetilde K,b_0>0$ such that
\[
\sup_{0<x<b}\E_x\taup b\le\widetilde Kb^{1-r_1},\qquad0<b<b_0.
\]
\end{theorem}
The proof is given in Section~\ref{sec:comp-proof}.

For $\alpha=1$, we use $\Delta_B$, $\Delta_J$ and $\Ccrit$ as defined above; in particular, $\Delta_J=r_3-r_1$.
\begin{theorem}[Classification for $\alpha=1$]\label{thm:endpoint}
Consider SDE \eqref{eq:sde-one}. The condition \criteriaE\ holds exactly when
\begin{equation}\label{eq:endpoint-entrance}
r_1<1,\qquad\mu>0,\qquad\Delta_B\ge0,\qquad\Delta_J>0,\qquad\mu\ge\Ccrit.
\end{equation}
Otherwise, the persistence condition \criteriaS\ holds. If \eqref{eq:endpoint-entrance} holds, there are $\widetilde K,b_0>0$ such that
\[
\sup_{0<x<b}\E_x\taup b\le \widetilde Kb^{1-r_1},\qquad0<b<b_0.
\]
\end{theorem}

Compared to Theorem~\ref{thm:comp}, the only difference is the strict inequality $\Delta_J>0$, which comes from the logarithmic term produced by the fixed truncation. 
Under (\ref{eq:endpoint-entrance}) the jump term never contributes to $\Ccrit$ here, so $\Ccrit=\frac{\sigma^2}{2}\ind_{\{\Delta_B=0\}}$. If $\gamma=0$, then $\Delta_J=+\infty$, so the condition $\Delta_J>0$ holds trivially. The proof is given in Section~\ref{sec:endpoint-proof}.

For \eqref{eq:sde-sub}, we call the drift term \emph{active} if $\mu\ne0$, and the Brownian and jump terms are called active as above. With each active term, we associate an exponent $d_i$ and a coefficient $c_i$, as listed in Table~\ref{tab:sub-log}. If at least one term is active, set
\begin{equation}\label{eq:d-m}
d=\min_{i\text{ active}}d_i,\qquad
m=\sum_{\substack{i\text{ active}\\d_i=d}}c_i.
\end{equation}
\begin{table}[htbp]
\centering
\caption{Exponents and coefficients of the active terms for $0<\alpha<1$.}\label{tab:sub-log}
\begin{tabular}{llll}
\toprule
Term & Active when & Exponent $d_i$ & Coefficient $c_i$\\
\midrule
Drift        &$\mu\ne0$&$r_1-1$&$\mu$\\
Brownian     &$\sigma>0$&$2r_2-2$&$-\frac{\sigma^2}{2}$\\
Stable jumps &$\gamma>0$&$r_3-\alpha$&$\gamma\Gamma(\alpha)$\\
\bottomrule
\end{tabular}
\end{table}
\begin{theorem}[Classification for $0<\alpha<1$]\label{thm:sub}
Consider SDE \eqref{eq:sde-sub}, and suppose that at least one term is active. The condition \criteriaE\ holds exactly when
\begin{equation}\label{eq:sub-entrance}
d<0\qquad\text{and}\qquad m\ge0.
\end{equation}
Otherwise, the persistence condition \criteriaS\ holds. If \eqref{eq:sub-entrance} holds, there are $\widetilde K,b_0>0$ such that
\[
\sup_{0<x<b}\E_x\taup b\le \widetilde Kb^{-d},\qquad0<b<b_0.
\]
\end{theorem}
If no term is active, then $X_t=x$ for all $t$, and \criteriaS\ holds trivially. Moreover, \criteriaE\ can hold even when $\mu\le0$, for instance when $r_3-\alpha<0$ is strictly smaller than every other active exponent. The proof is given in Section~\ref{sec:sub-proof}.

\subsection{Specializations and examples}\label{sec:examples}
In this section, we apply Theorems~\ref{thm:comp}--\ref{thm:sub} to four parameter regimes. Corollary~\ref{cor:homogeneous} considers $\sigma,\gamma>0$ with $r_1-1=2r_2-2=r_3-\alpha$, so that the drift, Brownian and jump terms have the same power of $x$ in the generator applied to $\log x$; Remark~\ref{rem:homogeneous} explains its connection with Lamperti's transformation. Corollary~\ref{cor:linear-jump-rate} considers $1<\alpha<2$, $\sigma=0$ and $r_3=1$, so that the jump rate $\gamma x^{r_3}$ is linear in $x$; Remark~\ref{rem:FR} compares it with Foucart and Rebotier~\cite{FR}. Corollary~\ref{cor:brownian} considers $\gamma=0$, that is, equations without jumps, either with $\sigma=0$ or with only Brownian noise, and shows that the exponent $1-r_1$ in the bounds on the mean first-passage time is sharp. Corollary~\ref{cor:pure-jumps} considers $0<\alpha<1$ and $\mu=\sigma=0$, so that the only term is the uncompensated stable noise, and shows that entrance can occur without any drift.
\begin{corollary}\label{cor:homogeneous}\label{cor:hom-sub}
Let $\alpha\in(0,1)\cup(1,2)$, and suppose that $\sigma,\gamma>0$ and both noise terms have the same power as the drift in the generator applied to $\log x$; that is,
\begin{equation}\label{eq:hom-sub}
r_1-1=2r_2-2=r_3-\alpha.
\end{equation}

\textup{(i)} If $1<\alpha<2$, then \criteriaE\ holds if and only if
\[
r_1<1,\qquad\mu\ge\frac{\sigma^2}{2}+\gamma\Gamma(\alpha).
\]

\textup{(ii)} If $0<\alpha<1$, then \criteriaE\ holds if and only if
\begin{equation}\label{eq:hom-sub-criterion}
r_1<1,\qquad\mu+\gamma\Gamma(\alpha)\ge\frac{\sigma^2}{2}.
\end{equation}

In both cases, \criteriaS\ holds otherwise.
\end{corollary}
\begin{proof}
\textup{(i)} By \eqref{eq:hom-sub}, $\Delta_B=\Delta_J=0$, so $\Ccrit=\sigma^2/2+\gamma\Gamma(\alpha)>0$. The result follows from Theorem~\ref{thm:comp}; the equality case $\mu=\Ccrit$ is covered by \eqref{eq:critical-comp}.
\textup{(ii)} Here $d=r_1-1$ and $m=\mu-\sigma^2/2+\gamma\Gamma(\alpha)$, so the result follows from Theorem~\ref{thm:sub}.
\end{proof}
\begin{remark}\label{rem:homogeneous}
If only one noise term is present, the same conclusions hold with the equality involving the absent term removed from \eqref{eq:hom-sub} and its coefficient set to zero. For $1<\alpha<2$ and $\sigma=0$, after the time rescaling described in the Introduction, the threshold $\mu\ge\gamma\Gamma(\alpha)$ becomes $\theta\ge\Gamma(\alpha)$, the complement of the condition $\theta<\Gamma(\alpha)$ for hitting zero in \cite[Theorem~1.1]{BDMZ}. More generally,
under \eqref{eq:hom-sub} with $r_1<1$, the process is a positive self-similar Markov process, and the L\'evy process associated with it by Lamperti's transformation has mean
\[
\mu-\frac{\sigma^2}{2}-\gamma\Gamma(\alpha)\quad\text{for }1<\alpha<2,\qquad
\mu-\frac{\sigma^2}{2}+\gamma\Gamma(\alpha)\quad\text{for }0<\alpha<1.
\]
Thus, \criteriaE\ holds exactly when this mean is nonnegative, that is, when the L\'evy process does not drift to $-\infty$; the critical case of zero mean is included. When this mean is nonnegative, \cite[Theorem~2]{CC06} and \cite[Theorem~4]{CKPR12}
give weak convergence of $\PP_x$ on Skorokhod space to the law
of the process started at zero as $x\downarrow 0$.
Under Lamperti's transformation, a relative jump $z$ becomes $\log(1+z)$.
The Lamperti L\'evy measure thus has tail
$U(y)=(\gamma c_\alpha/\alpha)(e^y-1)^{-\alpha}$, $y>0$.
When the mean is zero, since there are no negative jumps, $\int_1^\infty yU(y)\,dy<\infty$
gives finite mean for the ascending ladder height by
\cite[Remark~3]{CKPR12}.
If $\gamma>0$, the jump density ensures nonarithmeticity.
If $\gamma=0$, the Brownian component gives the same conclusion.
\end{remark}

\begin{corollary}\label{cor:linear-jump-rate}
Under the standing assumptions, suppose that
\[
  1<\alpha<2,\qquad
  \sigma=0,\qquad
  r_3=1,\qquad
  0<r_1<1,\qquad
  \mu,\gamma>0.
\]
Then \criteriaE~holds if and only if
\[
  r_1<2-\alpha
  \quad\text{or}\quad
  \bigl(r_1=2-\alpha\ \text{and}\ \mu\ge\gamma\Gamma(\alpha)\bigr).
\]
In every complementary regime within this subfamily, \criteriaS~holds.
Whenever \criteriaE~holds, there are constants $\widetilde{K},b_0>0$ such that
\[
  \sup_{0<x<b}\E_x\taup b
  \le \widetilde{K}b^{\,1-r_1},
  \qquad 0<b<b_0.
\]
\end{corollary}
\begin{proof}
The Brownian term is absent, so $\Delta_B=+\infty$, and
$\Delta_J=2-\alpha-r_1$.
If $r_1<2-\alpha$, then $\Delta_J>0$ and $\Ccrit=0$.
If $r_1=2-\alpha$, then $\Delta_J=0$ and
$\Ccrit=\gamma\Gamma(\alpha)$.
If $r_1>2-\alpha$, then $\Delta_J<0$.
The classification and the mean-passage bound therefore follow from
Theorem~\ref{thm:comp} and \eqref{eq:comp-mean}.
\end{proof}
\begin{remark}\label{rem:FR}
For $\alpha\in(0,1)\cup(1,2)$, the generator of Foucart and
Rebotier~\cite{FR} includes our subfamily with $r_3=1$,
$0<r_1<1$, $\mu,\gamma>0$, and either $\sigma=0$ or $r_2=1/2$.
In their notation, the drift-interaction mechanism is $\widehat{\Psi}(x)=-\mu x^{r_1}$, and the branching mechanism is
\[
\Psi(\lambda)=
\begin{cases}
\dfrac{\sigma^2}{2}\lambda^2+\gamma\lambda^\alpha,
   & 1<\alpha<2,\\[4pt]
\dfrac{\sigma^2}{2}\lambda^2-\gamma\lambda^\alpha,
   & 0<\alpha<1.
\end{cases}
\]
Under the assumptions of Corollary~\ref{cor:linear-jump-rate}, $\sigma=0$ and this reduces to $\Psi(\lambda)=\gamma\lambda^\alpha$. Here \(\Psi\) corresponds to our fully compensated stable-jump mechanism, whose contribution to the generator on \(e^{-\lambda x}\) is \(x\Psi(\lambda)e^{-\lambda x}\), while \(-\widehat{\Psi}(x)=\mu x^{r_1}\) is our deterministic drift coefficient. In \cite[Proposition~7.2]{FR}, the boundary zero is classified for the process with mechanisms $(\widehat\Psi,\Psi)$, so the roles of the two mechanisms are exchanged. Accordingly, write \(a\) for the parameter denoted there by \(\alpha\), and set \(a=r_1\), \(\widehat{\beta}=\alpha-1\), \(c=\mu\), and \(\widehat C=\gamma\), where \(\alpha\) on the right is our stable index.
Then their entrance regimes become $r_1<2-\alpha$, or
$r_1=2-\alpha$ and $\mu>\gamma\Gamma(\alpha)$. In each of these entrance regimes, Corollary~\ref{cor:linear-jump-rate}  gives
\criteriaE. It also gives \criteriaE~ at the endpoint
$r_1=2-\alpha$, $\mu=\gamma\Gamma(\alpha)$, which
\cite[Proposition~7.2]{FR} does not cover.
In their regular-boundary regime, the extended process can reach and leave zero, whereas here zero is absorbing, so \criteriaS\ refers to a different boundary convention. The corollary therefore does not recover their full classification: it proves the passage criterion and the mean-passage bound, but does not construct an entrance extension.
\end{remark}

\begin{corollary}\label{cor:brownian}
If $\sigma=\gamma=0$, \criteriaE~is equivalent to $r_1<1$ and $\mu>0$. If $\gamma=0$ and $\sigma>0$, \criteriaE~is equivalent to
\[
r_1<1,\qquad\mu>0,\qquad2r_2\ge r_1+1,\qquad\mu\ge\frac12\sigma^2\ind_{\{2r_2=r_1+1\}}.
\]
\end{corollary}
\begin{proof}
Both statements follow by substitution in Theorem~\ref{thm:comp}. For the deterministic equation, direct integration gives
\[
\taup b=\begin{cases}
\displaystyle\frac{b^{1-r_1}-x^{1-r_1}}{\mu(1-r_1)},&\mu>0,\ r_1\ne1,\\[8pt]
\displaystyle\frac{\log(b/x)}{\mu},&\mu>0,\ r_1=1,\\[8pt]
\infty,&\mu\le0.
\end{cases}
\]
For $\mu>0$, the path is continuous and strictly increasing, so these values do not depend on whether the upper passage is strict. For $r_1<1$ and $\mu>0$,
\[
\sup_{0<x<b}\E_x\taup b=\frac{b^{1-r_1}}{\mu(1-r_1)}.
\]
Hence the exponent $1-r_1$ in the bounds on the mean first-passage time of Theorems~\ref{thm:comp} and~\ref{thm:endpoint} cannot be increased in general.
\end{proof}

\begin{corollary}\label{cor:pure-jumps}
Let $0<\alpha<1$, $\mu=\sigma=0$ and $\gamma>0$. Then
\begin{equation}\label{eq:pure-jumps}
\criteriaE\quad\Longleftrightarrow\quad r_3<\alpha,
\end{equation}
and otherwise \criteriaS\ holds. If $r_3<\alpha$, then $\sup_{0<x<b}\E_x\taup b\le\widetilde{K}b^{\alpha-r_3}$ for small $b$.
\end{corollary}
\begin{proof}
Here $d=r_3-\alpha$ and $m=\gamma\Gamma(\alpha)>0$. The result follows from Theorem~\ref{thm:sub} and \eqref{eq:mean-sub}.
\end{proof}
\begin{remark}
By Corollary~\ref{cor:pure-jumps}, entrance without deterministic drift occurs exactly when the stable-driver exponent $r_3/\alpha$ is less than one. For $r_3<\alpha$, the process is an increasing positive self-similar Markov process, and the subordinator associated with it by Lamperti's transformation has finite mean. 
Bertoin and Caballero~\cite[Theorem~1]{BC02} identify the entrance law
at zero and prove convergence of the finite-dimensional distributions
as $x\downarrow 0$. Weak convergence on Skorokhod space follows from
\cite[Theorem~2]{CC06} or \cite[Theorem~4]{CKPR12}.
\end{remark}

%% file: 03-preliminary.tex
\section{Preliminaries}\label{sec3}
\subsection{The generators of the models}\label{sec:generators}

We introduce the following class of test functions. A function $f \in C^2((0,\infty))$ is said to be \emph{admissible} if, for every $\varepsilon > 0$,
\begin{equation}
\sup_{x \ge \varepsilon} \bigl( |f(x)| + |f'(x)| + |f''(x)| \bigr) < \infty .
\end{equation}
That is, $f$, $f'$ and $f''$ are bounded on $[\varepsilon,\infty)$ for each $\varepsilon > 0$. We stress that an admissible function can diverge at zero; for example, $f(x)=x^{-1}$ is admissible.

The generator of the solution to SDE \eqref{eq:sde-comp} with compensated stable jump noise is
\begin{equation}\label{eq:gen-comp}
L_>f(x):=\mu x^{r_1}f'(x)+\frac{\sigma^2}{2}x^{2r_2}f''(x)+\gamma x^{r_3}\int_0^\infty[f(x+z)-f(x)-zf'(x)]\nu_\alpha(dz).
\end{equation}
Note that the integral in \eqref{eq:gen-comp} converges whenever $f$ is admissible. Indeed, by Taylor's formula,
\[
\bigl|f(x+z)-f(x)-zf'(x)\bigr|\le \frac{z^2}{2}\sup_{y\ge x}|f''(y)|, \qquad 0<z\le 1,
\]
while
\[
\bigl|f(x+z)-f(x)-zf'(x)\bigr|\le 2\sup_{y\ge x}|f(y)|+z|f'(x)|, \qquad z>1.
\]
Since $1<\alpha<2$, we have $\int_0^1 z^2\,\nu_\alpha(dz)<\infty$ and $\int_1^\infty z\,\nu_\alpha(dz)<\infty$, so the integral is absolutely convergent.
Recall that $S_{a,b,t}=\taum a\wedge\taup b\wedge t$. Since $S_{a,b,t}<\tau_0\wedge\zeta$, It\^o's formula \cite[Section~4.4]{Applebaum} gives, for admissible $f$, $0<a<x<b$ and $t\ge0$,
\begin{equation}\label{eq:lyof-comp}
\begin{aligned}
f(X_{S_{a,b,t}})
&= f(x)
 + \int_0^{S_{a,b,t}} \mu X_s^{r_1} f'(X_s)\,ds
 + \int_0^{S_{a,b,t}} \frac{\sigma^2}{2} X_s^{2r_2} f''(X_s)\,ds\\
&\quad + \int_0^{S_{a,b,t}} \sigma X_{s-}^{r_2} f'(X_{s-})\,dW_s
 + \int_0^{S_{a,b,t}}\int_0^{\infty}\int_0^{\gamma X_{s-}^{r_3}}
   z f'(X_{s-})\,\widetilde N(ds,dz,du) \\
&\quad + \int_0^{S_{a,b,t}}\int_0^{\infty}\int_0^{\gamma X_{s-}^{r_3}}
   \big[f(X_{s-}+z)-f(X_{s-})-z f'(X_{s-})\big]\,N(ds,dz,du)\\
&= f(x)
 + \int_0^{S_{a,b,t}} L_> f(X_s)\,ds
 + \int_0^{S_{a,b,t}} \sigma X_{s-}^{r_2} f'(X_{s-})\,dW_s \\
&\quad + \int_0^{S_{a,b,t}}\int_0^{\infty}\int_0^{\gamma X_{s-}^{r_3}}
   \big[f(X_{s-}+z)-f(X_{s-})\big]\,\widetilde N(ds,dz,du).
\end{aligned}
\end{equation}

The generator of the solution to SDE \eqref{eq:sde-one} with truncated stable jump noise is
\begin{equation}\label{eq:gen-one}
L_1f(x):=\mu x^{r_1}f'(x)+\frac{\sigma^2}{2} x^{2r_2}f''(x)+\gamma x^{r_3}\int_0^\infty[f(x+z)-f(x)-zf'(x)\ind_{\{z\le1\}}]\nu_1(dz).
\end{equation}
Note that the integral in \eqref{eq:gen-one} converges whenever $f$ is admissible. Indeed, by Taylor's formula,
\[
\bigl|f(x+z)-f(x)-zf'(x)\bigr|\le \frac{z^2}{2}\sup_{y\ge x}|f''(y)|, \qquad 0<z\le 1,
\]
while
\[
\bigl|f(x+z)-f(x)\bigr|\le 2\sup_{y\ge x}|f(y)|, \qquad z>1.
\]
Since $\int_0^1 z^2\,\nu_1(dz)<\infty$ and $\nu_1((1,\infty))<\infty$, the integral is absolutely convergent. The large jumps are not compensated because $\int_1^\infty z\,\nu_1(dz)=\infty$.
For admissible $f$, $0<a<x<b$ and $t\ge0$, It\^o's formula as above gives
\begin{equation}\label{eq:lyof-one}
\begin{aligned}
f(X_{S_{a,b,t}})
&= f(x)
 + \int_0^{S_{a,b,t}} \mu X_s^{r_1} f'(X_s)\,ds
 + \int_0^{S_{a,b,t}} \frac{\sigma^2}{2} X_s^{2r_2} f''(X_s)\,ds\\
&\quad + \int_0^{S_{a,b,t}} \sigma X_{s-}^{r_2} f'(X_{s-})\,dW_s
 + \int_0^{S_{a,b,t}}\int_{(0,1]}\int_0^{\gamma X_{s-}^{r_3}}
   z f'(X_{s-})\,\tN(ds,dz,du) \\
&\quad + \int_0^{S_{a,b,t}}\int_{(0,1]}\int_0^{\gamma X_{s-}^{r_3}}
   \big[f(X_{s-}+z)-f(X_{s-})-z f'(X_{s-})\big]\,N(ds,dz,du)\\
&\quad + \int_0^{S_{a,b,t}}\int_{(1,\infty)}\int_0^{\gamma X_{s-}^{r_3}}
   \big[f(X_{s-}+z)-f(X_{s-})\big]\,N(ds,dz,du)\\
&= f(x)
 + \int_0^{S_{a,b,t}} L_1 f(X_s)\,ds
 + \int_0^{S_{a,b,t}} \sigma X_{s-}^{r_2} f'(X_{s-})\,dW_s \\
&\quad + \int_0^{S_{a,b,t}}\int_0^{\infty}\int_0^{\gamma X_{s-}^{r_3}}
   \big[f(X_{s-}+z)-f(X_{s-})\big]\,\tN(ds,dz,du).
\end{aligned}
\end{equation}

The generator of the solution to SDE \eqref{eq:sde-sub} with stable subordinator noise is
\begin{equation}\label{eq:gen-sub}
L_<f(x):=\mu x^{r_1}f'(x)+\frac{\sigma^2}{2} x^{2r_2}f''(x)+\gamma x^{r_3}\int_0^\infty[f(x+z)-f(x)]\nu_\alpha(dz).
\end{equation}
Note that the integral in \eqref{eq:gen-sub} converges whenever $f$ is admissible. Indeed, by the mean value theorem,
\[
\bigl|f(x+z)-f(x)\bigr|\le z\sup_{y\ge x}|f'(y)|, \qquad 0<z\le 1,
\]
while
\[
\bigl|f(x+z)-f(x)\bigr|\le 2\sup_{y\ge x}|f(y)|, \qquad z>1.
\]
Since $0<\alpha<1$, we have $\int_0^1 z\,\nu_\alpha(dz)<\infty$ and $\nu_\alpha((1,\infty))<\infty$, so the integral is absolutely convergent.
For admissible $f$, $0<a<x<b$ and $t\ge0$, It\^o's formula as above gives
\begin{equation}\label{eq:lyof-sub}
\begin{aligned}
f(X_{S_{a,b,t}})
&= f(x)
 + \int_0^{S_{a,b,t}} \mu X_s^{r_1} f'(X_s)\,ds
 + \int_0^{S_{a,b,t}} \frac{\sigma^2}{2} X_s^{2r_2} f''(X_s)\,ds\\
&\quad + \int_0^{S_{a,b,t}} \sigma X_{s-}^{r_2} f'(X_{s-})\,dW_s\\
&\quad + \int_0^{S_{a,b,t}}\int_0^{\infty}\int_0^{\gamma X_{s-}^{r_3}}
   \big[f(X_{s-}+z)-f(X_{s-})\big]\,N(ds,dz,du)\\
&= f(x)
 + \int_0^{S_{a,b,t}} L_< f(X_s)\,ds
 + \int_0^{S_{a,b,t}} \sigma X_{s-}^{r_2} f'(X_{s-})\,dW_s \\
&\quad + \int_0^{S_{a,b,t}}\int_0^{\infty}\int_0^{\gamma X_{s-}^{r_3}}
   \big[f(X_{s-}+z)-f(X_{s-})\big]\,\tN(ds,dz,du).
\end{aligned}
\end{equation}

\subsection{Power identities}\label{sec:powers}
Since $x^p$ and $\log x$ are not admissible,  we use a bounded modification of $x^p$ and an admissible barrier agreeing with $A - \log x - x^p$ near zero. The proofs of the main theorems use some standard integrals of these functions. In this section, we summarize those integrals whose proofs are left to the interested reader.


Write 
\[
B(u,v):=\frac{\Gamma(u)\Gamma(v)}{\Gamma(u+v)}=\int_0^1t^{u-1}(1-t)^{v-1}\,dt=\int_0^\infty y^{u-1}(1+y)^{-u-v}\,dy,\qquad u,v>0,
\]
for the beta function.

\begin{lemma}\label{lem:comp-integrals}
Let $1<\alpha<2$ and $x>0$.
\begin{enumerate}
\item[(i)] For $0<p<1$,
\begin{equation}\label{eq:comp-power-integral}
\int_0^\infty[(x+z)^p-x^p-px^{p-1}z]\nu_\alpha(dz)=-pR_px^{p-\alpha},\qquad
R_p:=\frac{\Gamma(\alpha-p)}{\Gamma(1-p)}.
\end{equation}
\item[(ii)]
\begin{equation}\label{eq:comp-log-integral}
\int_0^\infty\Bigl[\log(x+z)-\log x-\frac zx\Bigr]\nu_\alpha(dz)=-\Gamma(\alpha)x^{-\alpha}.
\end{equation}
\end{enumerate}
\end{lemma}
Hence, Lemma~\ref{lem:comp-integrals} gives
\begin{align}
L_>x^p&=p\mu x^{p+r_1-1}-\frac{\sigma^2}{2} p(1-p)x^{p+2r_2-2}-\gamma pR_px^{p+r_3-\alpha},\label{eq:comp-power}\\
L_>\log x&=\mu x^{r_1-1}-\frac{\sigma^2}{2} x^{2r_2-2}-\gamma\Gamma(\alpha)x^{r_3-\alpha}.\label{eq:comp-log}
\end{align}
For $0<p<1$,
\begin{equation}\label{eq:Rp-comp}
0<R_p<\Gamma(\alpha),\qquad R_p\longrightarrow\Gamma(\alpha)\quad(p\downarrow0).
\end{equation}
Indeed, for $0\le p<1$, both $\alpha-p$ and $1-p$ are positive, so $R_p>0$, and $R_0=\Gamma(\alpha)/\Gamma(1)=\Gamma(\alpha)$. Moreover, since $\alpha-1>0$,
\[
R_p=\frac{\Gamma(\alpha-1)}{B(\alpha-1,1-p)},\qquad
B(\alpha-1,1-p)=\int_0^1t^{\alpha-2}(1-t)^{-p}\,dt .
\]
For each $t\in(0,1)$, the integrand is strictly increasing in $p$, so $B(\alpha-1,1-p)$ is strictly increasing and $R_p$ is strictly decreasing on $[0,1)$. This gives $R_p<\Gamma(\alpha)$ for $0<p<1$. The limit follows from the continuity of $R_p$ at $p=0$.


For $\alpha=1$  write \[J_1f(x):=\int_0^\infty[f(x+z)-f(x)-zf'(x)\ind_{\{z\le1\}}]\nu_1(dz),\] so that the jump contribution to $L_1$ is $\gamma x^{r_3}J_1f(x)$. For every real $\theta<1$ define
\[
C_\theta:=\int_0^\infty[(1+v)^\theta-1-\theta v\ind_{\{v\le1\}}]v^{-2}\,dv.
\]

\begin{lemma}\label{lem:truncated-integrals}
Let $\theta<1$.
\begin{enumerate}
\item[(i)] $C_\theta$ is finite.
\item[(ii)] For $0<x<1$,
\begin{equation}\label{eq:trunc-power}
J_1x^\theta=c_1x^{\theta-1}(C_\theta+\theta\log x).
\end{equation}
\item[(iii)]
\begin{equation}\label{eq:trunc-log-const}
\int_0^\infty[\log(1+v)-v\ind_{\{v\le1\}}]v^{-2}\,dv=1.
\end{equation}
\item[(iv)] For $0<x<1$,
\begin{equation}\label{eq:trunc-log}
J_1\log x=c_1x^{-1}(1+\log x).
\end{equation}
\end{enumerate}
\end{lemma}

Consequently, for $0<x<1$ and $p<1$, Lemma~\ref{lem:truncated-integrals} with $\theta=p$ gives the following.
\begin{align}
L_1x^p&=p\mu x^{p+r_1-1}-\frac{\sigma^2}{2} p(1-p)x^{p+2r_2-2}+\gamma c_1x^{p+r_3-1}(C_p+p\log x),\label{eq:one-power}\\
L_1\log x&=\mu x^{r_1-1}-\frac{\sigma^2}{2} x^{2r_2-2}+\gamma c_1x^{r_3-1}(1+\log x).\label{eq:one-log}
\end{align}
The logarithmic factors in these identities come from the fixed truncation at size one.

\begin{lemma}\label{lem:sub-integrals}
Let $0<\alpha<1$ and $x>0$.
\begin{enumerate}
\item[(i)] For $0<p<\alpha$, with $R_p=\Gamma(\alpha-p)/\Gamma(1-p)$ as before,
\begin{equation}\label{eq:sub-power-integral}
\int_0^\infty[(x+z)^p-x^p]\nu_\alpha(dz)=pR_px^{p-\alpha}.
\end{equation}
\item[(ii)]
\begin{equation}\label{eq:sub-log-integral}
\int_0^\infty[\log(x+z)-\log x]\nu_\alpha(dz)=\Gamma(\alpha)x^{-\alpha}.
\end{equation}
\end{enumerate}
\end{lemma}
Hence, for $0<p<\alpha$, Lemma~\ref{lem:sub-integrals} gives
\begin{align}
L_< x^p&=p\mu x^{p+r_1-1}-\frac{\sigma^2}{2} p(1-p)x^{p+2r_2-2}+\gamma pR_px^{p+r_3-\alpha},\label{eq:sub-power}\\
L_<\log x&=\mu x^{r_1-1}-\frac{\sigma^2}{2} x^{2r_2-2}+\gamma\Gamma(\alpha)x^{r_3-\alpha}.\label{eq:sub-log}
\end{align}
The jump contribution is positive, and, for $0<p<\alpha$,
\begin{equation}\label{eq:Rp-sub}
R_p>\Gamma(\alpha),\qquad R_p\longrightarrow\Gamma(\alpha)\quad(p\downarrow0).
\end{equation}
Indeed, for $0\le p<\alpha$,
\[
R_p=\frac{B(\alpha-p,1-\alpha)}{\Gamma(1-\alpha)},\qquad
B(\alpha-p,1-\alpha)=\int_0^1t^{\alpha-p-1}(1-t)^{-\alpha}\,dt .
\]
For each $t\in(0,1)$, the integrand is strictly increasing in $p$, so $R_p$ is strictly increasing on $[0,\alpha)$. Together with $R_0=\Gamma(\alpha)$ and the continuity of $R_p$ at $p=0$, this gives \eqref{eq:Rp-sub}.

\subsection{Stopped Lyapunov estimates}\label{sec:lyapunov}

Throughout this section, $L$ denotes any of the three generators introduced in Section~\ref{sec:generators}. We first derive the stopped Dynkin formula for admissible functions. Note that admissibility implies condition~(3.1) of~\cite{MYZ}.
For $0<a<x<b$ and $t\ge0$, let
\[
M^f_t:=f(X_{S_{a,b,t}})-f(x)-\int_0^{S_{a,b,t}}Lf(X_s)\,ds .
\]
By \eqref{eq:lyof-comp}, \eqref{eq:lyof-one} and \eqref{eq:lyof-sub}, $M^f$ is the sum of a $dW$-integral and a $\tN$-integral. We claim that, for every admissible $f$,
\begin{equation}\label{eq:mart}
t\mapsto M^f_t\ \text{is a martingale}.
\end{equation}
Indeed, $M^f$ is a local martingale. By dominated convergence, using the bounds on the jump integrands established in Section~\ref{sec:generators}, $Lf$ is continuous on $(0,\infty)$, and in particular bounded on $[a,b]$. Since $f$ is admissible and $X_{S_{a,b,t}}\ge a$, $M^f$ is bounded on finite time intervals, hence a martingale. Taking expectations, we obtain
\begin{equation}\label{eq:dynkin}
\E_x f(X_{S_{a,b,t}})=f(x)+\E_x\int_0^{S_{a,b,t}}Lf(X_s)\,ds.
\end{equation}

Since the path may reach the level $b$ before the strict upward passage $\taup b$, generator inequalities will be needed on the interval $(0,b]$. By the continuity of $Lf$, any such inequality valid on $(0,b)$ extends to $b$.

\begin{lemma}[Persistence criterion]\label{lem:stability}
Given $b>0$, suppose that $V\ge0$ is admissible, $V(0+)=0$, and there are constants $d_b\ge0$ and $v_b>0$ such that
\[
LV(x)\le d_bV(x),\quad0<x<b,\quad\text{and}\quad\inf_{y\ge b}V(y)\ge v_b.
\]
Then, for all $0<x<b$ and $t\ge0$,
\begin{equation}\label{eq:stable-bound}
\PP_x(\taup b\le t)\le v_b^{-1}V(x)e^{d_bt}.
\end{equation}
In particular, $\PP_x(\taup b\le t)\to0$ as $x\downarrow0$.
If the hypotheses hold for every sufficiently small $b>0$, then \criteriaS\ holds.
\end{lemma}
\begin{proof}
Fix $0<a<x<b$ and $t\ge0$. By \eqref{eq:dynkin}, the inequality $LV\le d_bV$ on $(0,b]$ and the nonnegativity of $V$, the first inequality below holds; the second follows from Gronwall's inequality:
\[
\E_xV(X_{S_{a,b,t}})\le V(x)+d_b\int_0^t\E_xV(X_{S_{a,b,s}})\,ds\le V(x)e^{d_bt}.
\]
On $\{\taup b\le t,\,\taup b<\taum a\}$, we have $X_{S_{a,b,t}}=X_{\taup b}\ge b$, so $V(X_{S_{a,b,t}})\ge v_b$. Hence
\begin{equation}\label{eq:stable-step}
v_b\,\PP_x(\taup b\le t,\,\taup b<\taum a)\le V(x)e^{d_bt}.
\end{equation}
To let $a\downarrow0$, write
\[
\{\taup b\le t\}=\{\taup b\le t,\,\taup b<\taum a\}\cup\{\taum a<\taup b\le t\}.
\]
As $a\downarrow0$, the event $\{\taum a<\taup b\le t\}$ decreases to $\bigcap_{a>0}\{\taum a<\taup b\le t\}$, so it suffices to show that this intersection has probability zero. Since the process has no downward jumps, $X_{\taum a}=a$. On the intersection, the times $\taum a$ increase strictly as $a\downarrow0$, and we set $\xi=\lim_{a\downarrow0}\taum a\le\taup b$. Since $X_{\taum a}=a\to0$, we have $X_{\xi-}=0$. If $X_\xi=0$, then the process stays at zero after $\xi$ and cannot reach $b$. Hence $X_\xi>0$ and $\xi<\tau_0$, so the intersection is contained in the event that $X_{s-}=0$ and $\Delta X_s>0$ 
for some $s<\tau_0$ with $s\leq \tau_b^{+}\wedge t$. This  
 event has probability zero. Since $X_s>0$ for $s<\tau_0$, every $s<\tau_0$ with $X_{s-}=0$ satisfies $\Delta X_s=X_s>0$, that is, it is a jump time. A c\`adl\`ag path has at most countably many jump times, so the set $\{s<\tau_0:X_{s-}=0\}$ is countable, hence Lebesgue-null. The compensation formula, see \cite[Section~4.3.2]{Applebaum}, then gives, for each $n\ge1$,
\[
\E_x\sum_{s\le \tau_0\wedge\taup b\wedge t}\ind_{\{X_{s-}=0,\ \Delta X_s>1/n\}}
=\E_x\int_0^{\tau_0\wedge\taup b\wedge t}\ind_{\{X_{s-}=0\}}\,\gamma X_{s-}^{r_3}\,\nu_\alpha\bigl((1/n,\infty)\bigr)\,ds=0 .
\]
Letting $n\to\infty$, almost surely there is no $s<\tau_0$ with $s\le \taup b\wedge t$, $X_{s-}=0$ and $\Delta X_s>0$. Thus $\PP_x(\taum a<\taup b\le t)\to0$, and letting $a\downarrow0$ in \eqref{eq:stable-step} proves \eqref{eq:stable-bound}.

Since $V(0+)=0$, the right-hand side of \eqref{eq:stable-bound} tends to zero as $x\downarrow0$; if this holds for every sufficiently small $b>0$, letting $b\downarrow0$ gives \criteriaS.
\end{proof}

\begin{lemma}[Entrance criterion]\label{lem:entrance}
Given $\kappa>0$, suppose that there are constants $b_0,\widetilde K>0$, a nonnegative admissible $G$ with $G(0+)=\infty$, and nonnegative bounded admissible test functions $F_b$, $0<b<b_0$, such that
\begin{equation}\label{eq:entrance-tests}
LG(x)\le0,\quad0<x<b_0,\qquad LF_b(x)\ge m_b>0,\quad0<x<b,\quad\text{and}\quad\|F_b\|_\infty\le M_b,
\end{equation}
and $M_b/m_b\le\widetilde Kb^\kappa$. Then, for all $0<b<b_0$,
\begin{equation}\label{eq:entrance-bound}
\PP_x(\taup b<\infty)=1,\quad0<x<b,\quad\text{and}\quad\sup_{0<x<b}\E_x\taup b\le\widetilde Kb^\kappa,
\end{equation}
so \criteriaE\ holds. In addition,
\begin{equation}\label{eq:lower-escape}
\PP_x(\taum a<\taup b)\le\frac{G(x)}{G(a)},\quad0<a<x<b<b_0,
\end{equation}
whenever $G(a)>0$.
\end{lemma}
\begin{proof}
Fix $0<a<x<b<b_0$ and $t\ge0$. By \eqref{eq:dynkin}, the inequality $LF_b\ge m_b$, which extends to $x=b$ by the continuity of $LF_b$, and $0\le F_b\le M_b$ give
\[
m_b\,\E_xS_{a,b,t}\le\E_xF_b(X_{S_{a,b,t}})-F_b(x)\le M_b .
\]
Letting $t\to\infty$, monotone convergence gives
\begin{equation}\label{eq:two-sided-exit}
\E_x(\taum a\wedge\taup b)\le M_b/m_b .
\end{equation}
Similarly, $LG\le0$ on $(0,b_0)$ and $G\ge0$ give $\E_xG(X_{S_{a,b,t}})\le G(x)$. On $\{\taum a<\taup b,\,\taum a\le t\}$, we have $X_{S_{a,b,t}}=X_{\taum a}=a$, since downward passages are continuous. Hence
\[
G(a)\,\PP_x(\taum a<\taup b,\,\taum a\le t)\le G(x),
\]
and letting $t\to\infty$ proves \eqref{eq:lower-escape}.

To let $a\downarrow0$, take $a_n\downarrow0$ with $a_n<x$. By \eqref{eq:lower-escape}, $\PP_x(\taum{a_n}<\taup b)\le G(x)/G(a_n)\to0$, since $G(0+)=\infty$. These events decrease in $n$, so almost surely $\taum{a_n}\wedge\taup b=\taup b$ for all large $n$. Since $\taum{a_n}\wedge\taup b$ increases in $n$, monotone convergence and \eqref{eq:two-sided-exit} give
\[
\E_x\taup b\le M_b/m_b\le\widetilde Kb^\kappa .
\]
In particular, $\taup b<\infty$ $\PP_x$-almost surely. The bound does not depend on $x$, which proves \eqref{eq:entrance-bound}.

Finally, by Markov's inequality, for every $T>0$,
\[
\sup_{0<x<b}\PP_x(\taup b>T)\le\frac{\widetilde Kb^\kappa}{T}.
\]
Letting $b\downarrow0$ proves \criteriaE.
\end{proof}

Since $x^p$ is not admissible, we use the following bounded modification. Fix a smooth function $\chi\colon [0,\infty)\to[0,1]$ such that
$\chi=1$ on $[0,1]$ and $\chi=0$ on $[2,\infty)$.
For $H>0$ and $0<p<1$, define
\[
  V_H(x)\equiv V_{H,p}(x) := \int_0^x p\,t^{p-1}\chi(t/H)\,\mathrm{d}t,
  \qquad x\ge 0.
\]
The function $V_H$ is nondecreasing, belongs to $C^2((0,\infty))$, and is constant on $[2H,\infty)$. It satisfies $V_H(x)=x^p$ on $(0,H]$, $0\le V_H(x)\le x^p$ and $\|V_H\|_\infty\le(2H)^p$. In particular, $V_H$ is admissible.
 
\begin{lemma}[Approximation error]\label{lem:cap}
Given $0<x\le b$ and $H=Kb$ with $K\ge2$, for $0<p<\min(1,\alpha)$ with $Lx^p$ given by \eqref{eq:comp-power}, \eqref{eq:one-power} and \eqref{eq:sub-power}, we have 
\begin{equation}\label{eq:cap-stable}
0\le Lx^p-LV_H(x)\le C_{\alpha,p}\gamma x^{r_3}(Kb)^{p-\alpha},\qquad C_{\alpha,p}:=\frac{2^\alpha c_\alpha}{\alpha-p}.
\end{equation}
Moreover, for every $H>0$ and $0<x<H$,
\[LV_H(x)\le Lx^p .\]
\end{lemma}
\begin{proof}
Let $0<x<H$. Then $V_H$ and its first two derivatives agree with those of $x^p$ at $x$. Hence, the drift and diffusion terms cancel in the generator difference, and so do the terms involving $x^p$ and $px^{p-1}$ inside the jump integral. Only the jump integral remains in the generator difference. Its integrand is $(x+z)^p-V_H(x+z)\ge0$ and vanishes for $z\le H-x$. This proves the second statement and the lower bound in \eqref{eq:cap-stable}. Now let $0<x\le b$ and $H=Kb$ with $K\ge2$. Since $H-x\ge H/2$, the difference is bounded by
\[
c_\alpha\gamma x^{r_3}\int_{H/2}^\infty(x+z)^pz^{-1-\alpha}\,dz
\le\frac{2^\alpha c_\alpha}{\alpha-p}\gamma x^{r_3}H^{p-\alpha},
\]
since $p<\alpha$. Here $(x+z)^p\le2^pz^p$ on $z\ge H/2$, because $z\ge H/2\ge x$ there. With $H=Kb$, this gives the upper bound in \eqref{eq:cap-stable}, with $C_{\alpha,p}$ independent of $b$ and $K$.
\end{proof}


%% file: 04-proofs.tex
\section{Proofs of the main results}\label{sec:proofs}

To prove persistence in Theorems~\ref{thm:comp}, \ref{thm:endpoint} and \ref{thm:sub}, we apply Lemma~\ref{lem:stability} with the
truncated power \(V_{H,p}\) defined before Lemma~\ref{lem:cap}. To prove entrance,
we apply Lemma~\ref{lem:entrance} with \(F_b=V_{Kb,p}\) for \(0<b<b_0\). In each
entrance proof, we choose \(p>0\), \(K\ge 2\), and \(b_0>0\)
independently of \(b\), with \(p\) smaller than the gap between the leading exponent and each strictly larger exponent that occurs. To define the second test function \(G\), fix
\(\eta\in(0,1]\) and a smooth function \(\rho:(0,\infty)\to[0,1]\)
equal to one on \((0,\eta]\) and zero on \([2\eta,\infty)\). Set
\(F(x)=A-\log x-x^p\) and \(G(x)=\rho(x)F(x)\), choosing \(A\geq 0\) so that
\(F\ge 0\) on \((0,2\eta]\). Then \(G\) is nonnegative and admissible,
agrees with \(F\) on \((0,\eta]\), and tends to infinity as \(x\downarrow 0\).

Throughout these proofs, we omit generator terms whose coefficients are zero. Thus, \(\Delta_B\) enters the comparison only when \(\sigma>0\), and \(\Delta_J\) only when \(\gamma>0\).

\subsection{SDE with fully compensated stable jump noise}\label{sec:comp-proof}
\begin{proof}[Proof of persistence at zero in Theorem~\ref{thm:comp}]
Fix $0<p<1$, to be reduced in the last case below, and $H>0$, and take $b<H$. By Lemma~\ref{lem:cap}, $LV_H\le Lx^p$ on $(0,b)$. Moreover, $V_H(x)=x^p$ on $(0,b)$, and $\inf_{y\ge b}V_H(y)\ge b^p$ since $V_H$ is nondecreasing. We verify the hypotheses of Lemma~\ref{lem:stability} in each parameter regime outside \eqref{eq:comp-entrance}.

If $\mu\le0$, \eqref{eq:comp-power} gives $Lx^p\le0$. If $\mu>0$ and $r_1\ge1$, omitting the nonpositive stochastic terms gives
\[
Lx^p\le p\mu b^{r_1-1}x^p,\qquad0<x<b.
\]
Suppose $r_1<1$ and $\mu>0$. By \eqref{eq:comp-power},
\begin{equation}\label{eq:comp-factor}
Lx^p=px^{p+r_1-1}\Bigl[\mu-\frac{\sigma^2}{2}(1-p)x^{\Delta_B}-\gamma R_px^{\Delta_J}\Bigr].
\end{equation}
If $\Delta_B<0$ or $\Delta_J<0$, the corresponding term in the brackets tends to $-\infty$ as $x\downarrow0$ and dominates the constant $\mu$. The other stochastic term is nonpositive, so $Lx^p\le0$ near zero.

Finally, if $\Delta_B,\Delta_J\ge0$ but $0<\mu<\Ccrit$, choose $p>0$ so small that
\[
\mu-\frac{\sigma^2}{2}(1-p)\ind_{\{\Delta_B=0\}}-\gamma R_p\ind_{\{\Delta_J=0\}}<0.
\]
This is possible by \eqref{eq:Rp-comp}. The terms with $\Delta_B>0$ or $\Delta_J>0$ are nonpositive, so $Lx^p\le0$ near zero.

In each case, for all sufficiently small $b$, the hypotheses of Lemma~\ref{lem:stability} hold with $V=V_H$, $v_b=b^p$ and some $d_b\ge0$. Hence
\[
\PP_x(\taup b\le t)\le(x/b)^pe^{d_bt}\longrightarrow0\qquad\text{as }x\downarrow0,
\]
and Lemma~\ref{lem:stability} gives \criteriaS. These cases exhaust the complement of \eqref{eq:comp-entrance}.
\end{proof}

\begin{proof}[Proof of entrance in Theorem~\ref{thm:comp}]
Assume \eqref{eq:comp-entrance} and choose
\begin{equation}\label{eq:p-comp}
0<p<1-r_1,\qquad p<\Delta_B\text{ if }\Delta_B>0,\qquad p<\Delta_J\text{ if }\Delta_J>0.
\end{equation}
Define
\[
D_p:=p\bigl[\mu-\frac{\sigma^2}{2}(1-p)\ind_{\{\Delta_B=0\}}-\gamma R_p\ind_{\{\Delta_J=0\}}\bigr].
\]
By \eqref{eq:Rp-comp}, $D_p>0$ when $\mu>\Ccrit$. If $\mu=\Ccrit>0$, then at least one stochastic term is tied, i.e. $\sigma>0, \Delta_B=0$ or $\gamma>0, \Delta_J=0$, and
\begin{equation}\label{eq:critical-comp}
D_p=\frac{\sigma^2}{2} p^2\ind_{\{\Delta_B=0\}}+\gamma p[\Gamma(\alpha)-R_p]\ind_{\{\Delta_J=0\}}>0.
\end{equation}
With no tied term, $\Ccrit=0$ and $D_p=p\mu>0$. By \eqref{eq:comp-factor},
\[
Lx^p=x^{p+r_1-1}\Bigl[D_p-p\frac{\sigma^2}{2}(1-p)x^{\Delta_B}\ind_{\{\Delta_B>0\}}-p\gamma R_px^{\Delta_J}\ind_{\{\Delta_J>0\}}\Bigr].
\]
Choose $b_0\in(0,1]$ so small that the sum of the absolute values of the two remainder terms is at most $D_p/2$ for $0<x<b_0$.
Then
\begin{equation}\label{eq:lower-comp}
Lx^p\ge\frac{D_p}{2}\,x^{p+r_1-1},\qquad0<x<b_0.
\end{equation}
 We first show that $LG(x)\leq 0$ for all sufficiently small $x>0$,
where $G$ is the test function defined  at the beginning of Section \ref{sec:proofs}. Formula~\eqref{eq:comp-log} yields
\[
-L\log x=x^{r_1-1}\Bigl[-(\mu-\Ccrit)+\frac{\sigma^2}{2}x^{\Delta_B}\ind_{\{\Delta_B>0\}}+\gamma\Gamma(\alpha)x^{\Delta_J}\ind_{\{\Delta_J>0\}}\Bigr].
\]

The first term in the brackets is nonpositive. If $\Delta\in\{\Delta_B,\Delta_J\}$ is positive, then $\Delta>p$, so for $0<x<b_0$ we have $x^{\Delta}=x^px^{\Delta-p}\le x^pb_0^{\Delta-p}$. Reducing $b_0$, we may therefore assume that
\[
-L\log x\le\frac{D_p}{8}\,x^{p+r_1-1},\qquad0<x<b_0.
\]
Let $F$ and $G$ be as defined at the beginning of Section \ref{sec:proofs}. 
By \eqref{eq:lower-comp},
\[
LF(x)=-L\log x-Lx^p\le-\frac{3D_p}{8}\,x^{p+r_1-1},\qquad0<x<b_0.
\]
For $x < \eta/2$, the functions $G$ and $F$ coincide near $x$, so only the jump terms are different.
Since $G'(x)=F'(x)$, the terms $zG'(x)$ and $zF'(x)$ cancel, and since $G=F$ on $(0,\eta]$, the jump integrand vanishes for $z<\eta/2$. Hence
\begin{equation}\label{eq:barrier-error-comp}
LG(x)-LF(x)=\gamma x^{r_3}\int_{\eta/2}^\infty[G(x+z)-F(x+z)]\,\nu_\alpha(dz).
\end{equation}
For $z\ge\eta/2\ge x$, we have $\eta/2\le x+z\le2z$. Since $A\geq 0$,
\[
|G(x+z)-F(x+z)|\le|F(x+z)|\le A+\log(2/\eta)+\log(1+2z)+2^pz^p.
\]
Since $p<\alpha$, the right-hand side is integrable against $\nu_\alpha$ on $(\eta/2,\infty)$; denote this integral by $C_\eta$. Thus $|LG(x)-LF(x)|\le\gamma C_\eta x^{r_3}$ for $x<\eta/2$. Since $r_3-(p+r_1-1)=\alpha+\Delta_J-p>0$, we may reduce $b_0$ so that $b_0\le\eta/2$ and $\gamma C_\eta x^{r_3}\le\frac{D_p}{8}x^{p+r_1-1}$ for $0<x<b_0$. Consequently,
\[
LG(x)\le-\frac{D_p}{4}\,x^{p+r_1-1}\le0,\qquad0<x<b_0.
\]

Applying Lemma \ref{lem:cap}  to $F_b=V_{Kb}$ and using \eqref{eq:lower-comp}, we obtain
\[
LV_{Kb}(x)\ge\frac{D_p}{2}\,x^{p+r_1-1}-C_{\alpha,p}\gamma x^{r_3}(Kb)^{p-\alpha},\qquad0<x<b.
\]
If $\gamma = 0$, the truncation error vanishes. For $\gamma>0$, $r_3-(p+r_1-1)=\alpha+\Delta_J-p>0$. Since $\Delta_J\ge0$, for $x<b<1$ we obtain  
\begin{equation}\label{eq:cap-ratio-comp}
\frac{C_{\alpha,p}\gamma x^{r_3}(Kb)^{p-\alpha}}{x^{p+r_1-1}}
\le C_{\alpha,p}\gamma\,b^{\alpha+\Delta_J-p}(Kb)^{p-\alpha}=C_{\alpha,p}\gamma K^{p-\alpha}b^{\Delta_J}\le C_{\alpha,p}\gamma K^{p-\alpha}.
\end{equation}
Since $p<\alpha$, we can fix $K\ge2$ so large that $C_{\alpha,p}\gamma K^{p-\alpha}\le D_p/4$. Hence, since $p+r_1-1<0$,
\[
LV_{Kb}(x)\ge\frac{D_p}{4}\,x^{p+r_1-1}\ge\frac{D_p}{4}\,b^{p+r_1-1},\quad0<x<b,\qquad \|V_{Kb}\|_\infty\le(2K)^pb^p.
\]
Lemma~\ref{lem:entrance}, applied with $F_b=V_{Kb}$, $m_b=\frac{D_p}{4}b^{p+r_1-1}$ and $M_b=(2K)^pb^p$, gives
\begin{equation}\label{eq:comp-mean}
\sup_{0<x<b}\E_x\taup b\le\frac{M_b}{m_b}=\frac{4(2K)^p}{D_p}\,b^{1-r_1},\qquad0<b<b_0,
\end{equation}
and hence condition \criteriaE.
\end{proof}

\subsection{SDE with truncated stable jump noise}\label{sec:endpoint-proof}
\begin{proof}[Proof of persistence at zero in Theorem~\ref{thm:endpoint}]
Fix $0<p<1$, to be reduced in the last case below. By \eqref{eq:one-power}, for $0<x<1$,
\begin{equation}\label{eq:one-factor}
L_1x^p=px^{p+r_1-1}\Bigl[\mu-\frac{\sigma^2}{2}(1-p)x^{\Delta_B}+\gamma c_1x^{\Delta_J}\Bigl(\frac{C_p}{p}+\log x\Bigr)\Bigr].
\end{equation}
For all sufficiently small $x$, $C_p+p\log x<0$, so the jump term in the brackets is nonpositive; the Brownian term is always nonpositive. If $\mu\le0$, $L_1x^p\le0$ near zero. If $\mu>0$ and $r_1\ge1$, then omitting the nonpositive terms gives $L_1x^p\le p\mu x^{p+r_1-1}\le p\mu b^{r_1-1}x^p$ on $(0,b)$ for small $b$.

Suppose $r_1<1$ and $\mu>0$. If $\Delta_J\le0$, the jump term in \eqref{eq:one-factor} satisfies
\[
\gamma c_1x^{\Delta_J}(C_p/p+\log x)\longrightarrow-\infty\qquad\text{as }x\downarrow0,
\]
which dominates the positive constant $\mu$. If $\Delta_J>0$ but $\Delta_B<0$, the Brownian term $-\frac{\sigma^2}{2}(1-p)x^{\Delta_B}$ tends to $-\infty$ and dominates that constant. In the remaining complementary case, $\Delta_J>0$, $\Delta_B\ge0$ and $0<\mu<\Ccrit$. Then $\Delta_B=0$ and $\Ccrit=\frac{\sigma^2}{2}$, so the Brownian term equals $-\frac{\sigma^2}{2}(1-p)$, and we choose $p>0$ so small that $\mu-\frac{\sigma^2}{2}(1-p)<0$. The jump term remains nonpositive near zero. Thus $L_1x^p\le0$ near zero in each of these cases.

Fix $H > 0$ and take $0 < b < \min\{H, 1\}$.
By Lemma~\ref{lem:cap}, $L_1V_H\le L_1x^p$ on $(0,b)$. Lemma~\ref{lem:stability} then gives \eqref{eq:stable-bound}, since $V_H(x)=x^p$ on $(0,b)$ and $v_b=b^p$. Since this holds for all sufficiently small $b$, Lemma~\ref{lem:stability} gives \criteriaS.
\end{proof}

\begin{proof}[Proof of entrance in Theorem~\ref{thm:endpoint}]
Assume \eqref{eq:endpoint-entrance}. Choose
\[
0<p<1-r_1,\qquad p<\Delta_J,\qquad
p<\Delta_B\text{ if }\Delta_B>0.
\]
The leading coefficient of $L_1x^p/x^{p+r_1-1}$ is
\[
D_p=p\bigl[\mu-\frac{\sigma^2}{2}(1-p)\ind_{\{\Delta_B=0\}}\bigr]>0.
\]
Indeed, this is clear if $\mu>\Ccrit$; if $\mu=\Ccrit>0$, then $\Delta_B=0$ and $D_p=\frac{\sigma^2}{2} p^2>0$. By \eqref{eq:one-power},
\[
L_1x^p=x^{p+r_1-1}\Bigl[D_p-p\frac{\sigma^2}{2}(1-p)x^{\Delta_B}\ind_{\{\Delta_B>0\}}+\gamma c_1x^{\Delta_J}(C_p+p\log x)\Bigr].
\]
In the brackets, the Brownian term tends to zero because $x^{\Delta_B}\to0$ when $\Delta_B>0$, and the jump term tends to zero because $x^{\Delta_J}|C_p+p\log x|\to0$ when $\Delta_J>0$. Choose $b_0\in(0,1]$ so small that the sum of the absolute values of the two remainder terms is at most $D_p/2$ for $0<x<b_0$.
Then
\begin{equation}\label{eq:lower-one}
L_1x^p\ge\frac{D_p}{2}\,x^{p+r_1-1},\qquad0<x<b_0.
\end{equation}

We first show that $L_1G(x)\le0$ for all sufficiently small $x>0$, where $G$ is the test function defined at the beginning of Section~\ref{sec:proofs}. By \eqref{eq:one-log},
\[
-L_1\log x=x^{r_1-1}\Bigl[-(\mu-\Ccrit)+\frac{\sigma^2}{2}x^{\Delta_B}\ind_{\{\Delta_B>0\}}+\gamma c_1x^{\Delta_J}(-1-\log x)\Bigr].
\]
The first term in the brackets is nonpositive.
If $\sigma>0$ and $\Delta_B>0$, $p<\Delta_B$ gives $x^{\Delta_B-p}\to 0$ as $x\downarrow 0$. Otherwise the Brownian term in the brackets is zero. If $\gamma>0$, $p<\Delta_J$ gives
$x^{\Delta_J-p}\lvert 1+\log x\rvert\to 0$ as $x\downarrow 0$.
Reducing $b_0$, we may therefore assume that
\[
-L_1\log x\le\frac{D_p}{8}\,x^{p+r_1-1},\qquad0<x<b_0.
\]
Let $F$ and $G$ be as defined at the beginning of Section \ref{sec:proofs}. By \eqref{eq:lower-one},
\[
L_1F(x)=-L_1\log x-L_1x^p\le-\frac{3D_p}{8}\,x^{p+r_1-1},\qquad0<x<b_0.
\]
For $x < \eta/2$, the functions $G$ and $F$ coincide near $x$, so only the jump terms differ.
Since $G'(x)=F'(x)$, the terms $zG'(x)\ind_{\{z\le1\}}$ and $zF'(x)\ind_{\{z\le1\}}$ cancel, and since $G=F$ on $(0,\eta]$, the jump integrand vanishes for $z<\eta/2$. Hence,
\begin{equation}\label{eq:barrier-error-one}
L_1G(x)-L_1F(x)=\gamma x^{r_3}\int_{\eta/2}^\infty[G(x+z)-F(x+z)]\,\nu_1(dz).
\end{equation}
For $z\ge\eta/2\ge x$, we have $\eta/2\le x+z\le2z$. Since $A\geq 0$,
\[
|G(x+z)-F(x+z)|\le|F(x+z)|\le A+\log(2/\eta)+\log(1+2z)+2^pz^p.
\]
Since $p<1$, the right-hand side is integrable against $\nu_1$ on $(\eta/2,\infty)$; denote this integral by $C_\eta$. Thus $|L_1G(x)-L_1F(x)|\le\gamma C_\eta x^{r_3}$ for $x<\eta/2$. Since $r_3 \geq 0 > p + r_1 - 1$,
we may reduce $b_0$ so that $b_0\le\eta/2$ and $\gamma C_\eta x^{r_3}\le\frac{D_p}{8}x^{p+r_1-1}$ for $0<x<b_0$. Consequently,
\[
L_1G(x)\le-\frac{D_p}{4}\,x^{p+r_1-1}\le0,\qquad0<x<b_0.
\]

Applying Lemma \ref{lem:cap}  to $F_b=V_{Kb}$ and using \eqref{eq:lower-one}, we obtain
\[
L_1V_{Kb}(x)\ge\frac{D_p}{2}\,x^{p+r_1-1}-C_{1,p}\gamma x^{r_3}(Kb)^{p-1},\qquad0<x<b.
\]
If $\gamma = 0$, the error is zero. If $\gamma > 0$, $r_3-(p+r_1-1)=1+\Delta_J-p>0$. So for $0<x<b<1$,
\begin{equation}\label{eq:cap-ratio-one}
\frac{C_{1,p}\gamma x^{r_3}(Kb)^{p-1}}{x^{p+r_1-1}}
\le C_{1,p}\gamma\,b^{1+\Delta_J-p}(Kb)^{p-1}=C_{1,p}\gamma K^{p-1}b^{\Delta_J}\le C_{1,p}\gamma K^{p-1}.
\end{equation}
Since $p<1$, we have $K^{p-1}\to0$ as $K\to\infty$, so we can fix $K\ge2$ such that $C_{1,p}\gamma K^{p-1}\le D_p/4$. Hence, since $p+r_1-1<0$,
\[
L_1V_{Kb}(x)\ge\frac{D_p}{4}\,x^{p+r_1-1}\ge\frac{D_p}{4}\,b^{p+r_1-1},\quad0<x<b,\qquad\|V_{Kb}\|_\infty\le(2K)^pb^p.
\]
Lemma~\ref{lem:entrance}, applied with $F_b=V_{Kb}$, $m_b=\frac{D_p}{4}b^{p+r_1-1}$ and $M_b=(2K)^pb^p$, gives
\begin{equation}\label{eq:mean-one}
\sup_{0<x<b}\E_x\taup b\le\frac{M_b}{m_b}=\frac{4(2K)^p}{D_p}\,b^{1-r_1},\qquad0<b<b_0,
\end{equation}
and hence condition \criteriaE.
\end{proof}

\subsection{SDE with stable subordinator noise}\label{sec:sub-proof}
\begin{proof}[Proof of persistence at zero in Theorem~\ref{thm:sub}]
Choose $0<p<\alpha$, to be reduced in the case $d<0$, $m<0$ below, and use the truncated power $V_H$ with $H>0$. For $b<H$, $V_H(x)=x^p$ on $(0,b)$, $\inf_{y\ge b}V_H(y)\ge b^p$, and by Lemma~\ref{lem:cap}, $\Lsub V_H\le\Lsub x^p$ there. By \eqref{eq:sub-power} and Table~\ref{tab:sub-log},
\begin{equation}\label{eq:sub-factor}
\Lsub x^p=px^{p+d}\Bigl[\mu x^{d_D-d}-\frac{\sigma^2}{2}(1-p)x^{d_B-d}+\gamma R_px^{d_J-d}\Bigr],
\end{equation}
where $d_D=r_1-1$, $d_B=2r_2-2$ and $d_J=r_3-\alpha$.

If $d\ge0$, omit the nonpositive Brownian term and the drift term if $\mu<0$ in \eqref{eq:sub-power}. Every remaining term has the form $C x^{p+d_i}$ with $d_i\ge0$, so it is bounded by $Cb^{d_i}x^p$ on $(0,b)$. Hence $\Lsub V_H\le d_bV_H$ on $(0,b)$ for some finite $d_b\ge0$.

If $d<0$ and $m<0$, the terms in the brackets of \eqref{eq:sub-factor} with $d_i=d$ give the constant
\[
\mu\ind_{\{d_D=d\}}-\frac{\sigma^2}{2}(1-p)\ind_{\{d_B=d\}}+\gamma R_p\ind_{\{d_J=d\}},
\]
which tends to $m<0$ as $p\downarrow0$, by \eqref{eq:Rp-sub}. Fix $p>0$ so small that this constant is negative. The remaining terms in the brackets tend to zero, since their exponents $d_i-d$ are positive. Therefore $\Lsub x^p\le0$ near zero, and hence $\Lsub V_H\le0$ on $(0,b)$ for small $b$.

In both cases, for all sufficiently small $b$, Lemma~\ref{lem:stability} applies with $V=V_H$, $v_b=b^p$ and some $d_b\ge0$, so
\[
\PP_x(\taup b\le t)\le(x/b)^pe^{d_bt}\longrightarrow0\qquad\text{as }x\downarrow0,
\]
and \criteriaS\ holds. If no term is active, $X_t=x$ and \criteriaS\ is immediate. This exhausts the complement of \eqref{eq:sub-entrance}.
\end{proof}

\begin{proof}[Proof of entrance in Theorem~\ref{thm:sub}]
Assume $d<0$ and $m\ge0$. Choose
\begin{equation}\label{eq:p-sub}
0<p<\min\{\alpha,-d\},\qquad p<d_i-d\text{ for every active $i$ with }d_i>d.
\end{equation}
There are finitely many active terms, so such a $p$ exists. By \eqref{eq:sub-factor}, the leading coefficient is
\begin{equation}\label{eq:Hp-sub}
\begin{aligned}
D_p:={}&p\Bigl[\mu\ind_{\{d_D=d\}}-\frac{\sigma^2}{2}(1-p)\ind_{\{d_B=d\}}+\gamma R_p\ind_{\{d_J=d\}}\Bigr]\\
={}&p\Bigl[m+\frac{\sigma^2}{2}p\,\ind_{\{d_B=d\}}+\gamma[R_p-\Gamma(\alpha)]\ind_{\{d_J=d\}}\Bigr]>0.
\end{aligned}
\end{equation}
For $m>0$, positivity follows directly from \eqref{eq:Rp-sub}. If $m=0$, then the drift is not the only term with exponent $d$, since otherwise $m=\mu\ne0$. Hence $\sigma^2\ind_{\{d_B=d\}}+\gamma\ind_{\{d_J=d\}}>0$, and \eqref{eq:Rp-sub} gives $D_p>0$. By \eqref{eq:sub-factor},
\[
\Lsub x^p=x^{p+d}\Bigl[D_p+p\mu x^{d_D-d}\ind_{\{d_D>d\}}-p\frac{\sigma^2}{2}(1-p)x^{d_B-d}\ind_{\{d_B>d\}}+p\gamma R_px^{d_J-d}\ind_{\{d_J>d\}}\Bigr].
\]
The last three terms in the brackets tend to zero, so we can choose $b_0\in(0,1]$ such that the sum of their absolute values is at most $D_p/2$ for $0<x<b_0$. Then
\begin{equation}\label{eq:lower-sub}
\Lsub x^p\ge\frac{D_p}{2}\,x^{p+d},\qquad0<x<b_0.
\end{equation}

Let $F$ and $G$ be as defined at the beginning of Section \ref{sec:proofs}. By \eqref{eq:sub-log}  and
Table~\ref{tab:sub-log}, $\Lsub\log x=\sum_{i\text{ active}}c_ix^{d_i}$. Separating the terms with $d_i=d$, whose coefficients sum to $m$, we obtain
\begin{equation}\label{eq:barrier-sub}
\Lsub F(x)=-\Lsub\log x-\Lsub x^p=-mx^{d}-\sum_{d_i>d}c_ix^{d_i}-\Lsub x^p.
\end{equation}
The first term is nonpositive. For $0<x<b_0$ and $d_i-d>p$, we have $|c_i|x^{d_i}=|c_i|x^{p+d}x^{d_i-d-p}\le|c_i|b_0^{d_i-d-p}x^{p+d}$. Reducing $b_0$, we may therefore assume that the sum of their absolute values is at most $\frac{D_p}{8}x^{p+d}$ for $0<x<b_0$. By \eqref{eq:lower-sub},
\[
\Lsub F(x)\le-\frac{3D_p}{8}\,x^{p+d},\qquad0<x<b_0.
\]
For $x < \eta/2$, $G$ and $F$ coincide near $x$, so only the jump terms differ. Since $G=F$ on $(0,\eta]$, the jump integrand vanishes for $z<\eta/2$, and
\begin{equation}\label{eq:barrier-error-sub}
\Lsub G(x)-\Lsub F(x)=\gamma x^{r_3}\int_{\eta/2}^\infty[G(x+z)-F(x+z)]\nu_\alpha(dz).
\end{equation}
For $z\ge\eta/2\ge x$, we have $\eta/2\le x+z\le2z$. Since $A\geq 0$,
\[
|G(x+z)-F(x+z)|\le|F(x+z)|\le A+\log(2/\eta)+\log(1+2z)+2^pz^p.
\]
Since $p<\alpha$, the right-hand side is integrable against $\nu_\alpha$ on $(\eta/2,\infty)$; denote this integral by $C_\eta$. Thus $|\Lsub G(x)-\Lsub F(x)|\le\gamma C_\eta x^{r_3}$ for $x<\eta/2$. Whenever $\gamma>0$, we have $r_3-(p+d)=\alpha+(d_J-d)-p>0$, so we may reduce $b_0$ so that $b_0\le\eta/2$ and $\gamma C_\eta x^{r_3}\le\frac{D_p}{8}x^{p+d}$ for $0<x<b_0$. Consequently,
\[
\Lsub G(x)\le-\frac{D_p}{4}\,x^{p+d}\le0,\qquad0<x<b_0.
\]

Applying Lemma~\ref{lem:cap}  to $F_b=V_{Kb}$ and using \eqref{eq:lower-sub}, we obtain
\[
\Lsub V_{Kb}(x)\ge\frac{D_p}{2}\,x^{p+d}-C_{\alpha,p}\gamma x^{r_3}(Kb)^{p-\alpha},\qquad0<x<b.
\]
Since $r_3-(p+d)=\alpha+(d_J-d)-p>0$, $x<b<1$, and $d_J\ge d$ whenever $\gamma>0$,
\begin{equation}\label{eq:cap-ratio-sub}
\frac{C_{\alpha,p}\gamma x^{r_3}(Kb)^{p-\alpha}}{x^{p+d}}
\le C_{\alpha,p}\gamma\,b^{r_3-p-d}(Kb)^{p-\alpha}=C_{\alpha,p}\gamma K^{p-\alpha}b^{d_J-d}\le C_{\alpha,p}\gamma K^{p-\alpha}.
\end{equation}
Since $p<\alpha$, we have $K^{p-\alpha}\to0$ as $K\to\infty$, so we can fix $K\ge2$ such that $C_{\alpha,p}\gamma K^{p-\alpha}\le D_p/4$. Since $p+d<0$,
\[
\Lsub V_{Kb}(x)\ge\frac{D_p}{4}\,x^{p+d}\ge\frac{D_p}{4}\,b^{p+d},\quad0<x<b,\qquad\|V_{Kb}\|_\infty\le(2K)^pb^p.
\]
Lemma~\ref{lem:entrance}, applied with $F_b=V_{Kb}$, $m_b=\frac{D_p}{4}b^{p+d}$ and $M_b=(2K)^pb^p$, gives
\begin{equation}\label{eq:mean-sub}
\sup_{0<x<b}\E_x\taup b\le\frac{M_b}{m_b}=\frac{4(2K)^p}{D_p}\,b^{-d},\qquad0<b<b_0,
\end{equation}
and hence condition \criteriaE.
\end{proof}

%% file: append.tex
\section{Appendix}

\begin{proof}[Proof of Proposition~\ref{prop:PU}]
We use the localization argument of Li, Yang and Zhou~\cite[Theorem~3.1]{LYZ}, whose fully compensated equation assumes $\int_0^\infty(z\wedge z^2)\nu(dz)<\infty$. For $\alpha\le1$, the large jumps have infinite first moment and must be separated first. Between large jumps, we apply the monotone-kernel Tanaka argument of Fu and Li~\cite{FuLi} and of Li and Mytnik~\cite{LM}, using the same Brownian motion for both solutions.

Fix $0<a<x<b<\infty$. On $[a,b]$, the coefficients $\mu y^{r_1}$, $\sigma y^{r_2}$ and $\gamma y^{r_3}$ are bounded and Lipschitz, and $\gamma y^{r_3}$ is nondecreasing.

Write $\nu$ for $\nu_\alpha$, or $\nu_1$ when $\alpha=1$. In each regime, we compensate jumps of size at most one and leave larger jumps uncompensated. Writing $y=X_{t-}$, the jump terms of \eqref{eq:sde-comp} and \eqref{eq:sde-sub} become \begin{align}
\int_0^\infty\int_0^{\gamma y^{r_3}}z\tN(dt,dz,du)
&=\int_{(0,1]}\int_0^{\gamma y^{r_3}}z\tN(dt,dz,du)\notag\\
&+\int_{(1,\infty)}\int_0^{\gamma y^{r_3}}zN(dt,dz,du)-\frac{\gamma c_\alpha}{\alpha-1}y^{r_3}\,dt,\qquad 1<\alpha<2,\label{eq:drift-correction-comp}\\[8pt]
\int_0^\infty\int_0^{\gamma y^{r_3}}zN(dt,dz,du)
&=\int_{(0,1]}\int_0^{\gamma y^{r_3}}z\tN(dt,dz,du)\notag\\
&+\int_{(1,\infty)}\int_0^{\gamma y^{r_3}}zN(dt,dz,du)+\frac{\gamma c_\alpha}{1-\alpha}y^{r_3}\,dt,\qquad 0<\alpha<1,\label{eq:drift-correction}
\end{align}
since $\int_1^\infty z\,\nu_\alpha(dz)=c_\alpha/(\alpha-1)$ for $1<\alpha<2$ and $\int_0^1z\,\nu_\alpha(dz)=c_\alpha/(1-\alpha)$ for $0<\alpha<1$. For $\alpha=1$, the jump term of \eqref{eq:sde-one} already has this form. Hence, in all three regimes, the resulting drift is
\begin{equation}\label{eq:common-drift}
\begin{cases}
\displaystyle\mu y^{r_1}-\frac{\gamma c_\alpha}{\alpha-1}y^{r_3},&1<\alpha<2,\\[8pt]
\mu y^{r_1},&\alpha=1,\\[8pt]
\displaystyle\mu y^{r_1}+\frac{\gamma c_\alpha}{1-\alpha}y^{r_3},&0<\alpha<1.
\end{cases}
\end{equation}
Each drift is Lipschitz on $[a,b]$.

Only atoms with $u\le\gamma b^{r_3}$ affect the stopped paths. Among these, the atoms with $z>1$ form a Poisson process of finite rate $\gamma b^{r_3}\nu((1,\infty))$. We compare the solutions between consecutive large-jump atoms and update both paths at each atom. This uses only that the large jumps have finite activity, not that they have a finite first moment.

For $y,v\in[a,b]$, the small-jump kernel satisfies
\begin{equation}\label{eq:kernel-diff}
\int_0^1\int_0^\infty z^2\bigl|\ind_{\{u\le\gamma y^{r_3}\}}-\ind_{\{u\le\gamma v^{r_3}\}}\bigr|\,du\,\nu(dz)
=\gamma|y^{r_3}-v^{r_3}|\int_0^1z^2\nu(dz)\le C_{a,b}|y-v|.
\end{equation}
The integral is finite in all three regimes, so the stopped small-jump integrals are square-integrable martingales.

First consider the equation without large jumps, that is, with drift \eqref{eq:common-drift}, Brownian coefficient $\sigma y^{r_2}$ and compensated small jumps. For two solutions $X,\widehat X$ with the same initial value and driving noises, put $D=X-\widehat X$ and
\[
\tau_{a,b}=\inf\{t\ge0:X_t\notin(a,b)\text{ or }\widehat X_t\notin(a,b)\}.
\]
Since $\gamma y^{r_3}$ is nondecreasing, each jump difference is either zero or of the same sign as $D_{t-}$. Hence $|D_t|-|D_{t-}|-\operatorname{sgn}(D_{t-})\Delta D_t=0$, so the jump correction in Tanaka's formula vanishes. The continuous local time at zero also vanishes. Indeed, the quadratic variation density is $\sigma^2(X^{r_2}-\widehat X^{r_2})^2\le C_{a,b}|D|^2$, so the occupation-time approximation of this local time is bounded by
\[
\frac1{2\varepsilon}\int_0^{t\wedge\tau_{a,b}}\ind_{\{|D_s|<\varepsilon\}}\sigma^2\bigl(X_s^{r_2}-\widehat X_s^{r_2}\bigr)^2\,ds
\le C_{a,b}\varepsilon t\longrightarrow0.
\]
The stopped Brownian martingale is square integrable since $\sigma y^{r_2}$ is bounded on $[a,b]$.

Taking expectations in Tanaka's formula and using the Lipschitz bound for the drift gives
\[
\E|D_{t\wedge\tau_{a,b}}|\le C_{a,b}\int_0^t\E|D_{s\wedge\tau_{a,b}}|\,ds.
\]
Gronwall's inequality gives uniqueness up to and including $\tau_{a,b}$. Apply the argument between consecutive large-jump atoms of the full equation. At an atom $(t,z,u)$, equal pre-jump states $y$ receive the same increment $z\ind_{\{u\le\gamma y^{r_3}\}}$, including when the jump causes upper exit. There are only finitely many such atoms on each finite time interval. Interlacing therefore proves uniqueness up to and including exit from $(a,b)$.

It remains to remove the interior localization. Apply the result on $(1/n,n)$ for all sufficiently large $n$. The paths and exit values agree at each localization. 
The two solutions have common maximal interior lifetime $\tau_0\wedge\zeta$, since a continuous approach to zero in finite time is completed by absorption, the proof of Lemma~\ref{lem:stability} rules out a positive jump from a zero left limit before absorption, and explosion requires passage through every finite upper level. The boundary event and its time therefore agree for both solutions. Absorption at zero and the common value $\infty$ after explosion make the completed processes indistinguishable. The argument uses no regularity of the coefficients at zero.
\end{proof}

\medskip
\noindent\textbf{Remark.} For $0<\alpha<1$, the drift correction in \eqref{eq:drift-correction} cannot be dropped. Compensating small jumps while leaving the drift equal to $\mu x^{r_1}$ would add the term $-\frac{\gamma c_\alpha}{1-\alpha}x^{r_3}f'(x)$ to $\Lsub f(x)$. For $f(x)=\log x$, this term is $-\gamma c_\alpha x^{r_3-1}/(1-\alpha)$. Since $r_3-1<r_3-\alpha$ for $\alpha<1$, this term can dominate the jump term near zero and change the boundary classification. The uncompensated convention in \eqref{eq:sde-sub} is therefore essential to Theorem~\ref{thm:sub}.

\vskip 0.5cm
\noindent \textbf{Acknowledgments} The first author thanks Concordia University, where the work on this paper was started and completed during his visit. 

%% file: references.tex
\pdfbookmark[1]{References}{references}

%% file: main.bbl
\begin{thebibliography}{12}

\bibitem{Applebaum}
D. Applebaum, \emph{L\'evy Processes and Stochastic Calculus}, 2nd ed., Cambridge Studies in Advanced Mathematics \textbf{116}, Cambridge University Press, Cambridge, 2009.
\href{https://doi.org/10.1017/CBO9780511809781}{doi:10.1017/CBO9780511809781}.

\bibitem{BDS}
S. Baguley, L. Döring, and Q. Shi, The structure of entrance and exit at infinity for time-changed Lévy processes, \emph{Stochastic Processes and their Applications} \textbf{200} (2026), 105030. doi:10.1016/j.spa.2026.105030. arXiv:2410.07664.

\bibitem{BaiYang}
L.~Y. Bai and X. Yang, Boundary behaviors for a continuous-state nonlinear Neveu's branching process, \emph{Acta Mathematica Sinica, English Series} \textbf{40} (2024), 2005--2016. \href{https://doi.org/10.1007/s10114-024-2741-x}{doi:10.1007/s10114-024-2741-x}.

\bibitem{BDMZ}
J. Berestycki, L. D\"oring, L. Mytnik, and L. Zambotti, Hitting properties and non-uniqueness for SDEs driven by stable processes, \emph{Stochastic Processes and their Applications} \textbf{125} (2015), 918--940. \href{https://arxiv.org/abs/1111.4388}{arXiv:1111.4388}.


\bibitem{BC02}
J. Bertoin and M.-E. Caballero, Entrance from 0+ for increasing semi-stable Markov processes,
\emph{Bernoulli} \textbf{8} (2002), 195–205.

\bibitem{CC06}
M. E. Caballero and L. Chaumont, Weak convergence of positive self-similar Markov
processes and overshoots of Lévy processes, \emph{Annals of Probability} \textbf{34} (2006), 1012–1034.
doi:10.1214/009117905000000611.

\bibitem{CKPR12}
L. Chaumont, A. E. Kyprianou, J. C. Pardo, and V. Rivero, Fluctuation theory and exit
systems for positive self-similar Markov processes, \emph{Annals of Probability} \textbf{40} (2012), 245–279. doi:10.1214/10-AOP612.




\bibitem{FLZ21}
C. Foucart, P.-S. Li, and X. Zhou, Time-changed spectrally positive L\'evy processes started from infinity, \emph{Bernoulli} \textbf{27} (2021), 1291--1318. \href{https://doi.org/10.3150/20-BEJ1274}{doi:10.3150/20-BEJ1274}.

\bibitem{FR}
C. Foucart and F. Rebotier, Continuous-state branching processes with L\'evy--Khintchine drift-interaction: Laplace duality and Fellerian extensions, preprint (2026). \href{https://arxiv.org/abs/2605.06488v2}{arXiv:2605.06488v2}.

\bibitem{Fournier}
N. Fournier, On pathwise uniqueness for stochastic differential equations driven by stable L\'evy processes, \emph{Annales de l'Institut Henri Poincar\'e, Probabilit\'es et Statistiques} \textbf{49} (2013), 138--159. \href{https://doi.org/10.1214/11-AIHP420}{doi:10.1214/11-AIHP420}.

\bibitem{FuLi}
Z. Fu and Z. Li, Stochastic equations of non-negative processes with jumps, \emph{Stochastic Processes and their Applications} \textbf{120} (2010), 306--330. \href{https://doi.org/10.1016/j.spa.2009.11.005}{doi:10.1016/j.spa.2009.11.005}.

\bibitem{LYZ}
P.-S. Li, X. Yang, and X. Zhou, A general continuous-state nonlinear branching process, \emph{Annals of Applied Probability} \textbf{29} (2019), 2523--2555. \href{https://doi.org/10.1214/18-AAP1459}{doi:10.1214/18-AAP1459}.

\bibitem{LM}
Z. Li and L. Mytnik, Strong solutions for stochastic differential equations with jumps, \emph{Annales de l'Institut Henri Poincar\'e, Probabilit\'es et Statistiques} \textbf{47} (2011), 1055--1067. \href{https://doi.org/10.1214/10-AIHP389}{doi:10.1214/10-AIHP389}.

\bibitem{MYZ}
S. Ma, X. Yang, and X. Zhou, Boundary behaviors for a class of continuous-state nonlinear branching processes in critical cases, \emph{Electronic Communications in Probability} \textbf{26} (2021), Paper No.~6, 10~pages. \href{https://doi.org/10.1214/21-ECP374}{doi:10.1214/21-ECP374}. \href{https://arxiv.org/abs/2011.06389}{arXiv:2011.06389}.

\bibitem{Sato}
K.-I. Sato, \emph{L\'evy Processes and Infinitely Divisible Distributions}, Cambridge Studies in Advanced Mathematics \textbf{68}, Cambridge University Press, 1999.
\end{thebibliography}
